\documentclass[11pt, reqno]{amsart}
\usepackage{enumitem}
\usepackage{amsthm,amsmath,amssymb}

\usepackage{mathrsfs}
\usepackage{needspace,microtype}
\usepackage[bookmarksnumbered,hidelinks]{hyperref}
\hypersetup{
  pdftitle={Distance distortion, heat kernel estimates and backward pseudolocality for complete Ricci flows with bounded scalar curvature},
  pdfauthor={Wen-Qi Li, Yuanyuan Qu, Xingyu Song, Ling Wu}
}

\numberwithin{equation}{section}

\newtheorem{theorem}{Theorem}[section]

\theoremstyle{plain}
\newtheorem{proposition}[theorem]{Proposition}
\newtheorem{lemma}[theorem]{Lemma}
\newtheorem{corollary}[theorem]{Corollary}
\newtheorem{remark}[theorem]{Remark}
\def\eps{\varepsilon}

\def\be{\begin{equation}}
	\def\ee{\end{equation}}

\DeclareMathOperator{\diam}{diam}
\DeclareMathOperator{\Ric}{Ric}
\DeclareMathOperator{\Rm}{Rm}
\DeclareMathOperator{\supp}{supp}

\DeclareMathOperator{\Hess}{Hess}

\DeclareMathOperator{\Vol}{Vol}
\DeclareMathOperator{\Lip}{Lip}
\DeclareMathOperator{\tr}{tr}
\DeclareMathOperator{\Ent}{Ent}
\newcommand{\dd}{\,d}
\newcommand{\dm}{\,d\mu}
\newcommand{\ip}[2]{\langle #1,#2\rangle}
\newcommand{\heat}{\square}
\newcommand{\rev}{\mathcal L}
\newcommand{\HH}{H(x,t;y,s)}
\newcommand{\U}{\mathcal P}
\newcommand{\FF}{\mathcal F}
\newcommand{\NN}{\mathcal N}
\newcommand{\GH}{\mathrm{GH}}
\newcommand{\BB}{\mathcal B}

\allowdisplaybreaks[2]
\newcommand{\arxiv}[1]{\href{https://arxiv.org/abs/#1}{\mbox{arXiv:#1}}}

\begin{document}
\title[Distance distortion and heat kernel estimates under the Ricci flow]%
{Distance distortion, heat kernel estimates and backward
pseudolocality for complete Ricci flows with bounded scalar curvature}

\author{Wen-Qi Li}
\address{W.-Q. Li, School of Mathematical Sciences, Key Laboratory of MEA (Ministry of Education), Shanghai Key Laboratory of PMMP, East China Normal University, Shanghai 200241, China}
\email{51255500054@stu.ecnu.edu.cn}

\author{Yuanyuan Qu}
\address{Y.Y. Qu, School of Mathematical Sciences, Shanghai Key Laboratory of Pure Mathematics and Mathematical Practice, East China Normal University, Shanghai 200241, China}
\email{51285500012@stu.ecnu.edu.cn}

\author{Xingyu Song}
\address{X.Y. Song, School of Mathematical Sciences, Key Laboratory of MEA (Ministry of Education), Shanghai Key Laboratory of PMMP, East China Normal University, Shanghai 200241, China}
\email{xysong@math.ecnu.edu.cn}

\author{Ling Wu}
\address{L. Wu, School of Mathematics and Statistics, Yancheng Teachers University, 50 Kaifang Avenue, Yancheng 224002, China}
\email{18428000623@163.com}

\subjclass[2020]{53E20, 58J35}
\keywords{Ricci flow, scalar curvature, distance distortion, heat kernel, backward pseudolocality}
\begin{abstract}
In this paper, we first derive a distance distortion estimate for
complete Ricci flows with bounded scalar curvature without assuming
a lower bound on the initial entropy. This gives an affirmative
answer to a question of Shaosai Huang. As a consequence,
we obtain a pointed Gromov--Hausdorff compactness theorem without
assuming an upper bound on the initial diameter. Next, we establish
Gaussian upper and lower bounds for the heat kernel in terms of the
volumes of geodesic balls. We also derive estimates for the gradients in both space variables, the mixed
spatial derivative and the derivative with respect to the later
time variable. These estimates hold even when the earlier time is
zero. The constants depend only on the dimension.
Finally, we prove in any dimension a backward pseudolocality estimate
proposed by Ge and Jiang in dimension four. As an application, we
obtain a local $\eps$-regularity theorem for four-dimensional Ricci
flows.
\end{abstract}
\maketitle

\section{Introduction}\label{intro}

A bound on the scalar curvature of a Ricci flow controls the change
in volume of every fixed domain. Does it also control the change
in distance between two points? We prove a $1/2$-H\"older estimate
in time which is uniform for pairs of points a bounded distance
apart, even when the initial metrics collapse.

Let $(M^n,g(t))$, $0\le t\le1$, be a complete solution of Hamilton's
Ricci flow \cite{Ham82}
\begin{equation}\label{rf}
 \frac{\partial}{\partial t}g(t)=-2\Ric(g(t)).
\end{equation}

Throughout this paper, $M$ is connected and without boundary, and
$g(t)$ is smooth on $M\times[0,1]$. We denote by $\Rm$, $\Ric$ and
$R$ the curvature tensor, the Ricci tensor and the scalar curvature,
respectively. We write $d_t$ and $d\mu_t$ for the distance and the
volume element of $g(t)$.

To see the difficulty, compare the two first variation formulas
\[
 \frac{\partial}{\partial t}d\mu_t=-R\,d\mu_t,\qquad
 \frac{d}{dt}L_{g(t)}(\gamma)
      =-\int_\gamma\Ric(T_t,T_t)\dd\ell_t,
\]
where $\gamma$ is a fixed regular curve and $T_t$ is its unit
tangent with respect to $g(t)$. If $-Kg(t)\le\Ric\le Kg(t)$, then
\[
 e^{-K(t-s)}d_s(x,y)\le d_t(x,y)\le e^{K(t-s)}d_s(x,y).
\]
To bound the rate at which distance decreases, it suffices to
bound the Ricci curvature from above near the two endpoints
(see Perelman \cite[Lemma~8.3(b)]{Per} and Simon and Topping
\cite[Section~3]{ST}). A bound on the trace
of $\Ric$ gives no such estimate directly, even along a minimizing
geodesic.

A scalar curvature bound has a simple consequence for Hamilton's
analysis of singularities \cite{HamSing}. Suppose that $|R|\le R_0$
and consider a sequence of parabolic rescalings
\[
 g_j(q)=r_j^{-2}g(t_j+r_j^2q),\qquad r_j\longrightarrow0.
\]
Since $|R_{g_j}|\le r_j^2R_0$, any smooth limit on an open time
interval has vanishing scalar curvature. The evolution equation
$(\partial_t-\Delta)R=2|\Ric|^2$ then shows that the limit is
stationary and Ricci flat. This argument leaves open how much
distances can change on the original flow.

To pass to a smooth limit by Hamilton's compactness theorem
\cite{HamComp}, one needs curvature bounds and a uniform lower
bound for the injectivity radius at the base points. For blow-ups
at a finite singular time on a closed manifold, Perelman's no
local collapsing theorem \cite{Per}
provides the requisite volume bound at the curvature scale.
In dimension three, Perelman used $\kappa$-solutions to
describe the regions of high curvature and to identify the necks
along which surgery is performed \cite{Per,PerS}. For detailed
accounts, see Cao and Zhu \cite{CaoZhu}, Kleiner and Lott
\cite{KL}, and Morgan and Tian
\cite{MTp,MTg}.

For a sequence of closed flows, the noncollapsing constants
may degenerate. They can be controlled in terms of a lower bound
for Perelman's entropy. Write
$\nu[g,a]=\inf_{0<\tau\le a}\mu[g,\tau]$, where $\mu[g,\tau]$
is Perelman's $\mu$-entropy \cite{Per}. On closed manifolds,
Bamler and Zhang \cite[Theorem~1.1]{BZ2} sharpened their distance
estimate in \cite{BZ1} as follows. If $|R|\le R_0\le A$ on
$M\times[0,1]$ and $\nu[g(0),1+A^{-1}]\ge-A$ for some $A>0$, then
\[
 d_s(x,y)-C\sqrt{t-s}\le d_t(x,y)
 \le e^{C\sqrt{R_0(t-s)}}d_s(x,y)+C\sqrt{t-s}
\]
for $0\le s<t\le1$, where $C=C(n,A)$.

Let $(M_\eps,g_\eps)$ be the product
of a fixed flat $(n-1)$-torus of volume one with a circle of length
$\eps$. All distances are constant in time, and the diameters
stay bounded as $\eps\to0$. Yet the constant test function
$\eps^{-1/2}$ gives
\[
 \nu[g_\eps,1+A^{-1}]\le\mu[g_\eps,1]
        \le\ln\eps-\frac n2\ln(4\pi)-n\longrightarrow-\infty.
\]
Thus the entropy bound can degenerate even for stationary flows.

Shaosai Huang \cite[Theorem~1.1]{Huang} studied closed Ricci flows
with bounded scalar curvature for which the initial volume is small
compared with the $n$-th power of the initial diameter. Assuming
volume doubling and an $L^2$-Poincar\'e inequality at time zero,
he obtained a distance estimate on a time interval depending on the
ratio of the distance scale to the initial diameter. In
\cite[Section~7.1]{Huang} he drew an analogy with the theorem of
Colding and Naber \cite[Theorem~1.1]{CN} on the H\"older continuity
of small balls along the interior of a minimizing geodesic under
a lower Ricci curvature bound. Since their result allows collapse,
Huang asked whether the $1/2$-H\"older estimate of Bamler and Zhang
holds without a uniform lower bound for the initial entropy,
possibly under an upper bound for the initial diameter and a lower
bound for the initial Ricci curvature.

Our first theorem answers Huang's question. The distance estimate
itself requires neither of the two additional bounds. We also allow
$M$ to be noncompact and $|\Rm|$ to be unbounded.

\Needspace{9\baselineskip}
\begin{theorem}\label{distthm}
Let $(M^n,g(t))$, $0\le t\le1$, be a solution to the Ricci
flow \eqref{rf}. Suppose that $(M^n,g(t))$ is complete for each
$t\in[0,1]$ and
\begin{equation}\label{scalar}
 |R(x,t)|\le R_0\le1,\qquad \forall\,(x,t)\in M\times[0,1].
\end{equation}
Then there exists a constant $C$ depending only on $n$ such that
\begin{equation}\label{dist}
 d_s(x,y)-C\sqrt{t-s}\le d_t(x,y)
 \le e^{C\sqrt{R_0(t-s)}}d_s(x,y)+C\sqrt{t-s}
\end{equation}
for all $x,y\in M$ and $0\le s<t\le1$.
\end{theorem}

In particular,
\begin{equation}\label{holder}
 |d_t(x,y)-d_s(x,y)|\le C\big(1+\sqrt{R_0}\,d_s(x,y)\big)\sqrt{t-s}.
\end{equation}
If $\diam(M,g(0))\le D_0$, then \eqref{dist} with $s=0$ gives a
uniform $1/2$-H\"older constant $C(n)(1+D_0)$ in \eqref{holder}
for all pairs of points. On the other hand, consider hyperbolic
space of constant sectional curvature $-K$, where $n\ge2$ and
$0<K\le1/(n(n-1))$. The solution satisfies \eqref{scalar} and
$d_t=\sqrt{1+2(n-1)Kt}\,d_0$. Thus the dependence on distance in
\eqref{holder} is necessary (cf.~\cite{BZ2}).

The two bounds in \eqref{dist} come from evolving truncated
distance functions in opposite time directions. For the lower
bound we solve the forward heat equation with data at $s$, while
for the upper bound we solve the backward heat equation with data
at $t$. The corresponding Bochner formulas are
\[
 \begin{aligned}
 (\partial_q-\Delta_q)|\nabla u|^2&=-2|\Hess u|^2,\\
 (\partial_q+\Delta_q)|\nabla v|^2&=2|\Hess v|^2+4\Ric(\nabla v,\nabla v),
 \end{aligned}
\]
where $\partial_q u=\Delta_q u$ and $\partial_q v=-\Delta_q v$.
The Ricci terms cancel in the first formula and add in the second.
Proposition~\ref{ricprop} gives the integral bound needed to
control the last term.

Consider now a sequence of pointed Ricci flows. For closed flows
with bounded scalar curvature and a uniform lower bound on the
initial entropy, Bamler and Zhang
\cite[Corollaries~1.3 and~1.4]{BZ2} obtained pointed measured
Gromov--Hausdorff convergence of the time slices along a subsequence
and estimated the Gromov--Hausdorff distance between balls at
different times. Bamler \cite[Theorem~1.4]{BamC} studied the
regularity of the limit. See also \cite{BamF} for compactness of
super Ricci flows in the $\mathbb F$-distance.

When the initial metrics collapse, a ball of fixed radius may have
arbitrarily small volume. To bound the number of smaller balls
needed to cover it, it suffices to compare volumes at two scales.
Write $V_t(x,r)=\Vol_{g(t)}B_t(x,r)$, where $B_t(x,r)$ is the open
geodesic ball. In Lemma~\ref{volume} we prove that
\[
 V_t(x,2r)\le C(n)V_t(x,r),\qquad x\in M,\quad 0<r\le1,\quad 0\le t\le1.
\]
In particular, the volume doubling property at time zero follows
from the scalar curvature bound along the flow. For upper volume
bounds depending on the initial metric, see Q.~S.~Zhang \cite{Zvol}.

Combining this comparison with \eqref{holder} gives the following
compactness theorem. For a pointed proper metric space $(X,d,p)$
let $\BB_X(p,r)$ denote the closed ball of radius $r$ about $p$,
with the restricted distance and marked point $p$. We write
$\BB_t(p,r)$ for a time slice. For compact pointed spaces we use
the pointed Gromov--Hausdorff distance $d_{\GH}^*$, defined as half
the infimum of the distortions of correspondences containing the
pair of marked points.

\Needspace{15\baselineskip}
\begin{theorem}\label{compact}
Let $(M_i^n,g_i(t),p_i)$, $0\le t\le1$, be a sequence of pointed
Ricci flows satisfying the assumptions of Theorem~\ref{distthm}.
Denote by $d_{i,t}$ and $\BB_{i,t}(p_i,r)$ the distance and the
marked closed ball with respect to $g_i(t)$, respectively.
Then there exist a subsequence and a family of pointed proper
geodesic spaces $(X_t,d_{X_t},p_t)$ such that for every $0<A<\infty$,
\begin{equation}\label{pointed}
 \lim_{i\to\infty}
 \sup_{\substack{0\le t\le1\\0\le r\le A}}
 d_{\GH}^*\big(\BB_{i,t}(p_i,r),\BB_{X_t}(p_t,r)\big)=0
\end{equation}
along this subsequence. Moreover,
\begin{equation}\label{limittime}
 d_{\GH}^*\big(\BB_{X_s}(p_s,r),\BB_{X_t}(p_t,r)\big)
          \le C(n)(1+r)\sqrt{|t-s|}.
\end{equation}
In particular, if $\sup_i\diam(M_i,g_i(0))<\infty$, then along
the same subsequence the compact metric spaces $(M_i,d_{i,t})$
converge to $(X_t,d_{X_t})$ in the Gromov--Hausdorff sense uniformly
for $0\le t\le1$.
\end{theorem}

Thus a single subsequence gives uniform convergence in time and
on bounded intervals of radii. The estimate \eqref{limittime}
requires no identification of points in different limit spaces.

We next consider the heat equation
\begin{equation}\label{heateqn}
 \left(\frac{\partial}{\partial t}-\Delta_t\right)u(x,t)=0,
\end{equation}
where $\Delta_t$ is the Laplace--Beltrami operator of $g(t)$. Let
$\HH$ denote its minimal heat kernel with respect to $d\mu_s(y)$.
For fixed $(x,t)$ it satisfies the conjugate heat equation
\begin{equation}\label{conjeqn}
 \left(-\frac{\partial}{\partial s}-\Delta_s+R(y,s)\right)\HH=0.
\end{equation}

The flat tori $M_\eps$ illustrate a second effect of collapse.
For fixed $\tau=t-s>0$, the constant eigenfunction alone contributes
$\eps^{-1}$ to $H(x,t;x,s)$. Thus even for a stationary flow the
on-diagonal upper bound $C(n)\tau^{-n/2}$ cannot hold uniformly.
For $\eps\le\sqrt\tau$ below the injectivity radius of the fixed
factor, the volume of a ball of radius $\sqrt\tau$ is comparable
to $\eps\tau^{(n-1)/2}$. This suggests using the reciprocal of the
volume at the diffusion scale.

For a fixed metric this is the normalization in the Gaussian
estimates of Li and Yau \cite{LY} under nonnegative Ricci curvature.
For earlier upper bounds see Cheng, Li and Yau \cite{CLY}.
Grigor'yan \cite{Gr} and Saloff-Coste \cite{SC} related the
parabolic Harnack inequality to volume doubling and the Poincar\'e
inequality. For heat kernel estimates under Bakry--\'Emery
curvature bounds see \cite{SWZ1,SWZ2}.

For time-dependent metrics, Guenther \cite{Gue} studied the
fundamental solution and Buzano and Yudowitz \cite{BY} obtained
Gaussian upper bounds for evolving manifolds. Under the Ricci flow,
Q.~S.~Zhang \cite{Zgrad} and Cao and Zhang \cite{CZ} derived
estimates for the conjugate heat kernel. On complete manifolds,
Zhu \cite[Theorems~1.3 and~1.4]{Zhu} proved two-sided Gaussian
bounds in terms of ball volumes assuming a lower Ricci curvature
bound and $\int_0^T\sup_M|\Ric|(\cdot,t)\dd t<\infty$.

On a closed Ricci flow with $R\le R_0$ on $M\times[0,T)$,
$R_0>0$, Bamler and Zhang \cite[Theorem~1.4]{BZ1} obtained
two-sided Gaussian estimates with factor $(t-s)^{-n/2}$ and a
Gaussian upper bound for $|\nabla_x H|$. Their estimates hold for
$t-s\le A/R_0$ and $s>A^{-1}(t-s)$, where $A>0$, with constants
depending on $n$, $A$ and a lower bound for $\nu[g(0),2T]$.
For extensions to super Ricci flows see Kunikawa and Sakurai
\cite{KSa}.

Bamler \cite[Theorems~7.2 and~7.5]{BamH} obtained an upper bound
for $H$ and a gradient bound for $\ln H$ in the $x$ variable in
terms of the pointed Nash entropy. In his Gaussian upper bound
the distance at time $s$ is measured from an $H_n$-center of
$(x,t)$ and the volume factor is
$(t-s)^{-n/2}\exp\{-\NN_{x,t}(t-s)\}$. For related results along
the K\"ahler--Ricci flow see L.~Zhang and Z.~Zhang \cite{ZZ}.

Under \eqref{scalar} we can use $d_s(x,y)$ and $V_s(y,\sqrt{t-s})$
in both Gaussian bounds, including when $s=0$. We also estimate the
gradients in both space variables. The estimate at the earlier
point presents an additional difficulty. Differentiation of
\eqref{conjeqn} in $y$ introduces the term
$H\nabla R$, for which \eqref{scalar} gives no direct bound.
For gradient estimates along the Ricci flow see
\cite{BCP,SWZ,Zgrad}. In particular, the conjugate heat equation
estimate in \cite[Theorem~1.5]{SWZ} assumes a bound on $|\nabla R|$.

\Needspace{19\baselineskip}
\begin{theorem}\label{heatthm}
Under the assumptions of Theorem~\ref{distthm}, for any $x,y\in M$
and $0\le s<t\le1$, denote
$\tau=t-s$, $l=\sqrt{\tau}$, $V=V_s(y,l)$ and $D=d_s(x,y)/l$.
Then there exist positive constants $c$ and $C$ depending only on $n$
such that
\begin{equation}\label{gaussian}
 \frac{c}{V}\exp\left\{-CD^2\right\}
 \le\HH\le\frac{C}{V}\exp\left\{-cD^2\right\}.
\end{equation}
Moreover,
\begin{align}
 |\nabla_x\ln H|+|\nabla_y\ln H|&\le\frac{C}{\sqrt\tau}(1+D),
       \label{loggrad}\\
 |\nabla_x H|+|\nabla_y H|&\le\frac{C}{\sqrt\tau\, V}e^{-cD^2},
       \label{grad}\\
 |\nabla_x\nabla_y H|&\le\frac{C}{\tau V}e^{-cD^2},\label{mixed}\\
 \left|\frac{\partial}{\partial t}\ln H\right|
       &\le\frac{C}{\tau}(1+D^2),\label{logtime}\\
 \left|\frac{\partial H}{\partial t}\right|
       =|\Delta_{t,x}H|&\le\frac{C}{\tau V}e^{-cD^2},\label{time}
\end{align}
where the norms in $x$ and $y$ are taken with respect to $g(t)$ and
$g(s)$, respectively. In the above estimates, one can replace
$d_s(x,y)$ and $V_s(y,l)$ by $d_t(x,y)$ and $V_t(y,l)$, respectively.
\end{theorem}

\begin{remark}\label{flat}
The same obstruction to replacing $V$ by $\tau^{n/2}$ occurs on
noncompact manifolds. On $\mathbb R^{n-1}\times S^1$ with the flat
product metric and circle length $\eps$, the constant Fourier mode
on $S^1$ gives $H(x,t;x,s)\ge\eps^{-1}(4\pi\tau)^{-(n-1)/2}$.
On $\mathbb R^n$ we have
\[
 \sqrt\tau\,|\nabla_x\ln H|=\sqrt\tau\,|\nabla_y\ln H|=\frac D2,
 \qquad \tau\frac{\partial}{\partial t}\ln H=-\frac n2+\frac{D^2}{4}.
\]
Hence the orders of $D$ in \eqref{loggrad} and \eqref{logtime}
are optimal.
\end{remark}

The two ways of normalizing the heat kernel are related by
Corollary~\ref{Nprop}. Integrating the logarithm of \eqref{gaussian}
against the conjugate heat kernel measure, we obtain
\[
 C^{-1}\frac{V_t(x,\sqrt\tau)}{\tau^{n/2}}
   \le \exp\{\NN_{x,t}(\tau)\}
   \le C\frac{V_t(x,\sqrt\tau)}{\tau^{n/2}}.
\]
Thus on the diagonal the factor in \cite{BamH} is comparable to
$1/V_s(x,\sqrt\tau)$ by Lemma~\ref{volume}.

We can also compare the centers. Let $d\nu(y)=H(x,t;y,s)\dm_s(y)$.
If $(z,s)$ is an $H_n$-center of $(x,t)$, then
$\int_M d_s^2(z,y)\dd\nu(y)\le H_n\tau$ by
\cite[Definition~3.10]{BamH}. On the other hand,
\eqref{expmom} gives $\int_M d_s^2(x,y)\dd\nu(y)\le C(n)\tau$.
Since $\nu$ is a probability measure, the triangle inequality
yields $d_s(x,z)\le C(n)\sqrt\tau$.

We turn to a local question about curvature. Perelman's
pseudolocality theorem \cite[Theorem~10.1]{Per} gives a forward
curvature estimate on a smaller ball under a scalar curvature lower
bound and an almost Euclidean isoperimetric inequality on the
initial ball. See also Wang \cite{BW} and Huang and Peng \cite{HP2}.
Suppose instead that
$|\Rm|(\cdot,T)\le r^{-2}$ on $B_T(p,r)$. How far back in time
can one control the curvature on $B_T(p,r/2)$?

Chen and Wang \cite{CW} studied backward curvature estimates for
noncollapsed Ricci flows with bounded scalar curvature and bounded
$L^{n/2}$ curvature energy. On closed manifolds, Bamler and Zhang
\cite[Theorem~1.5]{BZ1} proved a backward pseudolocality theorem
under a local scalar curvature upper bound and an initial entropy
lower bound. Bamler \cite[Theorem~2.47]{BamS} subsequently obtained
a backward estimate for closed flows on $[T-r^2,T]$ assuming
\[
 V_T(p,r)\ge\alpha r^n,\qquad
 |\Rm|(\cdot,T)\le(\alpha r)^{-2}\quad\text{on } B_T(p,r),
\]
without a scalar curvature bound along the flow. For another
proof see He and Yan \cite[Appendix~B]{HY}.

In dimension four, Ge and Jiang \cite[Section~6]{GJ} proposed
that a scalar curvature bound along the flow should suffice to
obtain a backward estimate even if the final ball is collapsed. We prove
their estimate in every dimension.

\Needspace{12\baselineskip}
\begin{theorem}\label{backthm}
Under the assumptions of Theorem~\ref{distthm}, there exists a constant
$\delta>0$ depending only on $n$ such that the following holds.
For any $p\in M$, $0<T\le1$ and $0<r\le\sqrt{2T}$, if
\[
 |\Rm|(x,T)\le r^{-2},\qquad \forall\,x\in B_T(p,r),
\]
then
\begin{equation}\label{back}
 |\Rm|(x,t)\le 2r^{-2},\qquad
 \forall\,(x,t)\in B_T(p,r/2)\times[T-\delta r^2,T].
\end{equation}
\end{theorem}

To recover \cite[(6.1)]{GJ}, let $(M^4,g(t))$, $-1<t<1$, be a
complete Ricci flow with $|R|\le1$. Apply Theorem~\ref{backthm} to
$\widetilde g(t)=2g((t-1)/2)$, $0\le t\le1$, with $T=1$ and
$\widetilde r=\sqrt2\,r$. Rescaling gives the stated estimate for
the full range $0<r\le1$.

One consequence is that the curvature scale of a time slice
controls the parabolic curvature scale (Corollary~\ref{radii}).
For example, if $r\le\sqrt T$ and $|\Rm|(\cdot,T)\le r^{-2}$ on
$B_T(p,r)$, then at $(p,T)$ we have
\[
 |\Ric|\le C\sqrt{R_0}\,r^{-1},\qquad
 |\partial_t\Rm|\le C\sqrt{R_0}\,r^{-3}.
\]
In particular, after rescaling the ball to unit radius, the Ricci
curvature at its center is bounded by $C\sqrt{R_0}\,r$.

This improvement at small scales is useful in dimension four.
On an Einstein four-manifold, Cheeger and Tian
\cite{CT} obtained a local curvature estimate from the smallness
of the scale-invariant integral of $|\Rm|^2$, even on a collapsed
ball. For related results under bounded Ricci curvature see Li
\cite{Li,Li2}. For a closed four-dimensional Ricci flow with
bounded scalar curvature, Ge and Jiang \cite[Theorem~1.5]{GJ}
proved a curvature estimate when this integral is small over the
whole manifold at a given time. Jian \cite{Jian} extended their
result to an integral bound on the scalar curvature. For volume
estimates and convergence under a uniform $L^p$ bound on $R$,
$p>2$, see Liu and Simon \cite{LS}.

Ge and Jiang observed in \cite[Remark~1.6]{GJ} that a local
backward estimate would allow one to replace the whole manifold
by a ball. Combining Theorem~\ref{backthm} with the results of
Cheeger--Tian and Li in the form given in \cite[Theorem~3.4]{GJ},
we obtain the following result.

\Needspace{12\baselineskip}
\begin{theorem}\label{energythm}
Under the assumptions of Theorem~\ref{distthm}, let $n=4$. Then
there exist positive constants $\eps_0$, $c$ and $C$ such that for any
$p\in M$, $0<T\le1$ and $0<r\le\sqrt{2T}$, if
\begin{equation}\label{energy}
 \int_{B_T(p,r)}|\Rm|^2(x,T)\dm_T(x)\le\eps_0,
\end{equation}
then
\[
 \sup_{B_T(p,r/2)}|\Rm|(\cdot,T)\le\frac{C}{r^2},\qquad
 \sup_{B_T(p,r/4)\times[T-cr^2,T]}|\Rm|\le\frac{C}{r^2},
\]
where the balls in both estimates are taken at the final time.
\end{theorem}

Here the integral is taken on a single time slice. In particular,
we do not require smallness of the normalized integral
\[
 \frac{r^4}{V_T(p,r)}\int_{B_T(p,r)}|\Rm|^2\dm_T,
\]
which can be much larger on a collapsed ball.

We describe the main points of the proofs. In \cite{BZ2} the
Gaussian estimates of \cite{BZ1} enter the proof of distance
distortion. In our setting the volume comparison needed for
the Gaussian estimates is itself a consequence of distance
distortion. We therefore begin with estimates for solutions of
the heat equation that do not involve volumes of balls.

Let $P_{s,t}f$ solve \eqref{heateqn} with initial value $f$ at
time $s$, and let $u(\cdot,q)=Q_{q,t}f$ solve
\[
 (\partial_q+\Delta_q)u=0,\qquad u(\cdot,t)=f.
\]
This backward equation has no potential term. For the forward heat
equation we use $|\nabla_tP_{s,t}f|\le P_{s,t}|\nabla_sf|$.
Haslhofer and Naber \cite[Theorem~1.5]{HaNa} showed that this
estimate characterizes super Ricci flows under the uniform bounds
in \cite[(1.3)]{HaNa}.

For the backward equation we must estimate the Ricci term in the
Bochner formula. Here it matters which space-time point in the heat
kernel is held fixed. Indeed,
$(\partial_q-\Delta_q)R=2|\Ric|^2$ and the maximum principle give
\[
 \int_s^t\!\!\int_M H(x,t;z,q)|\Ric|^2(z,q)\dm_q(z)\dd q\le R_0
\]
with the later point $(x,t)$ fixed. What we need for $Q$ is an
estimate with the earlier point $(y,s)$ fixed, namely
\begin{equation}\label{ricintro}
 \int_s^t\!\!\int_M H(z,q;y,s)|\Ric|(z,q)\dm_q(z)\dd q
                  \le C\sqrt{R_0(t-s)}.
\end{equation}
For an evolving metric we cannot pass from one estimate to the
other by interchanging the space variables of the kernel.

Put $v(z,q)=H(z,q;y,s)$. Both $v$ and $R$ satisfy forward
parabolic equations. Consequently, when we differentiate
$\int_M\chi Rv\dm_q$ with a cut-off function $\chi$, integration
by parts produces the term $2\int_M\chi R\Delta_qv\dm_q$.
The cancellation in the forward Bochner formula gives
\[
 (\partial_q-\Delta_q)(v|\nabla\ln v|^2)
       =-2v|\Hess\ln v|^2.
\]
From this identity we obtain, on $I=[(s+t)/2,t]$,
\[
 \int_I\!\!\int_M|\Delta_qv|\dm_q\dd q\le C,\qquad
 \int_I\!\!\int_M v|\Ric|^2\dm_q\dd q\le CR_0,
\]
where the second inequality follows by returning to the derivative
of $\int_M\chi Rv\dm_q$. Applying the Cauchy--Schwarz inequality
on each successive dyadic interval towards $s$ and summing gives
\eqref{ricintro} (Proposition~\ref{ricprop}).

By comparison with the conjugate equation, for $h\ge0$ we have
\[
 Q_{s,q}h(y)\le e^{R_0(q-s)}
       \int_M H(z,q;y,s)h(z)\dm_q(z).
\]
Taking $h=|\Ric|(\cdot,q)$, we can now use \eqref{ricintro}
in the backward Bochner formula. In Lemma~\ref{qgradlemma}
we obtain
\[
 |\nabla_sQ_{s,t}f|^2\le
 e^{C\sqrt{R_0(t-s)}}Q_{s,t}|\nabla_tf|^2.
\]
For bounded $1$-Lipschitz data at the prescribed time, both
$P_{s,t}f$ and $Q_{s,t}f$ differ from $f$ by at most $C\sqrt{t-s}$.
Applying these estimates to truncations of $d_s(x,\cdot)$ and
$d_t(x,\cdot)$, respectively, proves \eqref{dist}.

A further difficulty arises in passing from the gradient estimate
for $Q$ to a Harnack inequality. Let $f$ be smooth with bounded
gradient and $0<\eps\le f\le A$. Put $u_q=Q_{q,t}f$ and
$Y_q=|\nabla_q\ln u_q|^2$. The gradient estimate applied to $u_q$
involves $Q_{s,q}(u_q^2Y_q)$, whereas the derivative of
$Q_{s,q}(u_q\ln u_q)$ is $Q_{s,q}(u_qY_q)$. To obtain the latter
weight, in Proposition~\ref{entropyprop} we keep the factor $u_q$
and replace $\ln u_q$ on $[s,s+L]\subset[s,t]$ by
\[
 Q_{q,\sigma(q)}\ln u_{\sigma(q)},\qquad
 \sigma(q)=q+\theta\min\{q-s,s+L-q\},\quad 0<\theta\le1/2.
\]
This leaves the endpoint values unchanged. The two slopes
$1+\theta$ and $1-\theta$ give different weights to the two
halves of the interval. Writing
$E(L)=\int_s^{s+L}Q_{s,q}(u_qY_q)\dd q$, we obtain
\[
 \frac{E(L/2)}{L/2}\le
       \big(1+C(R_0L)^{1/3}\big)\frac{E(L)}L .
\]
The exponent $1/3$ comes from balancing $\theta$ against
$\sqrt{R_0L/\theta}$. Since $E(L)/L$ tends to $|\nabla_s u_s|^2/u_s$
as $L\downarrow0$, iteration gives the required gradient estimate.

We now have Harnack inequalities in both time directions. Applying
them to characteristic functions of balls yields volume doubling.
At time zero we use $Q_{0,t}$ for $t>0$, and at time one we use
$P_{s,1}$ for $s<1$. For comparison, the usual proof of Gaussian
upper bounds on a fixed manifold starts with volume comparison
and uses a mean value inequality and Davies' integral estimate
\cite{Dav,SWZ1,SWZ2}. Here we apply Corollary~\ref{pharnack} with
$p=3/2$ and use duality to bound the $L^3(d\mu_m)$ norms of
$H(x,t;\cdot,m)$ and $H(\cdot,m;y,s)$, where $m=(s+t)/2$.
An exponential moment estimate and the reproducing formula then
give the upper bound in \eqref{gaussian}. For the lower bound we
first find a point near $y$ where the kernel is large and then
integrate a gradient estimate of Hamilton type.

To estimate $|\nabla_y\ln H|$ we put
$w_q=e^{R_0(m-q)}H(x,t;\cdot,q)$ for $s\le q\le m$. Duhamel's
formula gives
\[
 w_s=Q_{s,m}w_m+\int_s^m Q_{s,q}\big((R_0-R(\cdot,q))w_q\big)\dd q .
\]
We apply the gradient estimate of Proposition~\ref{entropyprop}
to $Q_{s,q}$ with data $(R_0-R)w_q$. Since $0\le R_0-R\le2R_0$
and $(q-s)^{-1/2}$ is integrable at $q=s$, no derivative of $R$
is needed. To estimate $\partial_t\ln H$ we apply a local Laplacian
estimate at the scale $\sqrt{t-s}/(1+D)$. At this scale the
$x$-gradient estimate and the reproducing formula bound the kernel
on a backward parabolic neighborhood of $(x,t)$ by $C\HH$.

The proof of backward pseudolocality uses \eqref{dist} and is
independent of the Gaussian bounds. The local derivative
estimates in Lemma~\ref{derivatives} require a curvature bound on a
parabolic neighborhood. Initially we have such a bound only on the
final ball. We compare $F=\min\{r,|\Rm|^{-1/2}\}$ with
\[
 W(z,q)=\left(\lambda r\phi(z,q)-\frac{B(T-q)}r\right)_+,
\]
where $\phi$ is a heat cut-off function. At a positive maximum
$(x,t)$ of $W-F$, the maximality itself gives a curvature bound
on a backward parabolic neighborhood of radius $F(x,t)/2$.
Lemma~\ref{derivatives} then bounds $\partial_t F$ from above by
$C\sqrt{R_0}$, contradicting the choice of $B$. This first gives
a bound of the form $Cr^{-2}$.
Integrating the estimate for $|\partial_t\Rm|$ over a shorter
interval then gives the factor $2$ in \eqref{back}.

The outline of the paper is as follows. In Section~\ref{secpre}
we establish estimates for the heat equation on complete manifolds
and construct cut-off functions. Section~\ref{secdistance} proves
Theorem~\ref{distthm}. In Section~\ref{sechar} we prove the Harnack
inequalities, volume comparison and Theorem~\ref{compact}.
Sections~\ref{secgauss} and~\ref{seclocal} contain the proof of
Theorem~\ref{heatthm} and two mean value inequalities.
Sections~\ref{secback} and~\ref{secenergy} prove
Theorems~\ref{backthm} and~\ref{energythm}, respectively. In the
appendix we prove a dissipation formula for Perelman's
$\FF$-functional with arbitrary probability measures as final data
and apply it to the pointed Nash entropy.

\subsection*{Disclosure on AI assistance.} The research problem and the principal mathematical ideas were formulated by the authors.The authors used OpenAI's ChatGPT (\mbox{GPT-6.2} and \mbox{GPT-6.3}) to explore arguments, assist with checking some computations and polishing the exposition. 
All mathematical claims, citations, and final arguments remain the responsibility of the authors. 

\section{Heat evolution on complete manifolds}\label{secpre}

In this section, we first derive some estimates for solutions to
the heat equation on complete manifolds. With the help of these
estimates, we construct cut-off functions which will be used in
the proofs of the main results.

Throughout the rest of the paper, we assume that $(M^n,g(t))$
satisfies the assumptions of Theorem~\ref{distthm}. Unless otherwise
specified, $c$ and $C$ denote positive constants depending only on
$n$, which may vary from line to line. We use the convention
$\Delta=\operatorname{div}\nabla$.

\subsection*{The three evolution operators}
For $0\le s<t\le1$ and a bounded measurable function $f$, let
\[
 P_{s,t}f(x)=\int_M\HH f(y)\dm_s(y),\qquad
 P^*_{s,t}f(y)=\int_M\HH f(x)\dm_t(x).
\]
Then $P_{s,t}f$ is a solution to \eqref{heateqn} with initial
value $f$ at time $s$, and $P_{s,t}^*f$ is a solution to
\eqref{conjeqn} with final value $f$ at time $t$. We also denote by
$u(y,s)=Q_{s,t}f(y)$ the solution to the backward heat equation
\begin{equation}\label{backeq}
 (\partial_s+\Delta_s)u=0,\qquad u(\cdot,t)=f .
\end{equation}
Here all the solutions are obtained by exhaustion. More precisely,
let $\{\Omega_j\}$ be an increasing sequence of relatively compact
smooth domains exhausting $M$. We first solve the corresponding
equations on $\Omega_j$ with zero boundary values on
$\partial\Omega_j$. When $f\ge0$, by the maximum principle, the
solutions are nondecreasing in $j$. If $f$ changes sign, we
consider its positive and negative parts separately. For bounded
measurable functions, the initial and final values are taken in
the $L^1_{\rm loc}$ sense.

Since $\partial_t d\mu_t=-R\,d\mu_t$, we have
\begin{equation}\label{density}
 e^{-R_0(t-s)}d\mu_s\le d\mu_t\le e^{R_0(t-s)}d\mu_s.
\end{equation}
Applying the maximum principle on each of the above domains and passing
to the limit, we get
\begin{equation}\label{dual}
 \begin{split}
 P_{s,t}1\le1,\qquad Q_{s,t}1&\le1,\\
 e^{-R_0(t-s)}Q_{s,t}f\le P^*_{s,t}f&\le e^{R_0(t-s)}Q_{s,t}f
                 \quad\text{for } f\ge0.
 \end{split}
\end{equation}
In particular, the limits are finite for bounded $f$. For any
nonnegative measurable function $f$, we define the above operators
by monotone convergence. Letting $j\to\infty$ in the reproducing
formulas on $\Omega_j$, we get
\[
 P_{s,t}f=P_{q,t}P_{s,q}f,\qquad
 Q_{s,t}f=Q_{s,q}Q_{q,t}f,\qquad s<q<t.
\]
The reproducing formulas for the kernels follow in the same way.

Since the curvature tensor may be unbounded, let us explain the
convergence of the kernels in more detail. Denote by $K(y,s;x,t)$
the kernel of $Q_{s,t}$ with respect to $d\mu_t(x)$. By \eqref{dual},
we have
\[
 e^{-R_0(t-s)}K(y,s;x,t)\le \HH
                   \le e^{R_0(t-s)}K(y,s;x,t).
\]
The same inequalities hold for the Dirichlet kernels on $\Omega_j$.
Hence the integrals of either kernel with respect to $d\mu_s(y)$
or $d\mu_t(x)$ are bounded independently of $j$. As functions of
$(y,s)$, $H$ and $K$ satisfy \eqref{conjeqn} and \eqref{backeq},
respectively. As functions of $(x,t)$, they satisfy
\[
 \partial_t H=\Delta_t H,\qquad \partial_t K=\Delta_t K+RK.
\]
Applying the local $L^1$ estimates and the interior derivative
estimates for parabolic equations first in one pair of variables
and then in the other, we obtain locally smooth convergence of
the Dirichlet kernels for $s<t$. By taking one-sided parabolic
cylinders, the same argument applies when $s=0$ or $t=1$.

For bounded smooth $f$, we can also apply the local estimates up
to the time at which $f$ is prescribed. For bounded measurable
$f$, let $E\subset M$ be a compact set and take a relatively compact
smooth domain $\Omega$ containing $E$. Write $f=f_1+f_2$, where
$f_1$ has compact support and $f_2=0$ on $\overline\Omega$.
For $f_1$, the $L^1$ convergence on $E$ follows by approximation
and the above bounds on the integrals of the kernels. For $f_2$,
take a smooth function $0\le\eta\le1$ on $\overline\Omega$ such that
$\eta=0$ on $E$ and $\eta=1$ near $\partial\Omega$. Let $h$ denote
the time elapsed from the initial or final time, as the case may be.
Comparing the solutions on $\Omega$ with
\[
 \pm\|f_2\|_\infty e^{R_0h}(\eta+Ch),\qquad
 C\ge\sup_{0\le q\le1}\|\Delta_q\eta\|_{L^\infty(\Omega)},
\]
we see that they converge uniformly to zero on $E$ as $h\to0$.
The constants in these local estimates are used only in passing
to the limit.

Let $\heat=\partial_q-\Delta_q$ and $\rev=\partial_q+\Delta_q$.
For any $C^{2,1}$ function $b=b(\cdot,q)$ supported in a fixed compact
subset of $M$ for all $q\in[s,t]$, we have
\begin{equation}\label{test}
 \frac{d}{dq}P_{q,t}b(\cdot,q)=P_{q,t}(\heat b),\qquad
 \frac{d}{dq}Q_{s,q}b(\cdot,q)=Q_{s,q}(\rev b).
\end{equation}
Indeed, differentiating under the integral sign and integrating by
parts, we see that the term involving $R$ in the adjoint equation
cancels the term arising from $\partial_qd\mu_q=-R\,d\mu_q$.
Integrating \eqref{test} with respect to $q$, we can also take
the endpoints $s$ and $t$ in the resulting formulas.

\subsection*{Forward estimates and cut-off functions}

We first recall some estimates for $P_{s,t}$. The conservation
of mass follows from the work of Kuwada and Philipowski \cite{KP}.
See also Huang and Peng \cite[Lemma 2.3]{HP} for a direct proof.
For the gradient estimate and the contraction of the
$2$-Wasserstein distance under the backward Ricci flow on closed
manifolds, we refer to Arnaudon, Coulibaly and Thalmaier \cite{ACT}
and McCann and Topping \cite{MT}, respectively. The Laplacian estimate on closed manifolds
is due to Bamler and Zhang \cite[Lemma 3.1]{BZ1}. We give the
details in the complete case, including the commutator estimate
needed in Lemma~\ref{qdisplemma}.

\begin{lemma}\label{forward}
For any $0\le s<t\le1$, we have $P_{s,t}1=1$. Let $f$ be a smooth
bounded function with bounded gradient with respect to $g(s)$. Then
\begin{equation}\label{forwardgrad}
 |\nabla_t P_{s,t}f|\le P_{s,t}|\nabla_s f|.
\end{equation}
For any bounded Lipschitz function $f$ with $\Lip_{g(s)}f=L$, we have
\begin{equation}\label{forwardlap}
 \Lip_{g(t)}P_{s,t}f\le L,\quad
 |\Delta_tP_{s,t}f|\le\frac{CL}{\sqrt{t-s}},\quad
 |P_{s,t}f-f|\le CL\sqrt{t-s}.
\end{equation}
Moreover, for any $f\in C^\infty_0(M)$,
\begin{equation}\label{comm}
 |\Delta_tP_{s,t}f-P_{s,t}\Delta_s f|
       \le\sqrt{2R_0}\,\|\nabla_s f\|_\infty.
\end{equation}
\end{lemma}

\begin{proof}
Since $M$ may be noncompact and the Ricci curvature may be unbounded,
we first explain how to apply the maximum principle in our case.
Fix a point $o\in M$. For each $A>2$, the balls $B_q(o,2A)$,
$0\le q\le1$, are contained in a fixed compact set. Indeed, fix $q_0\in[0,1]$. Since $(M,g(q_0))$ is complete,
$\overline{B_{q_0}(o,4A)}$ is compact. Hence $g(q)>\frac14g(q_0)$ on
this ball for $q$ sufficiently close to $q_0$. Any curve from $o$ leaving this
ball has length greater than $2A$ with respect to $g(q)$ up to its first
exit. The assertion follows by taking a finite covering of $[0,1]$.

Let $\zeta$ be a nonincreasing smooth function on $[0,\infty)$ such
that $0\le\zeta\le1$, $\zeta=1$ on $[0,1]$, $\zeta=0$ on $[2,\infty)$
and $|\zeta'|^2\le C\zeta$. Set $\zeta_A(x,q)=\zeta(d_q(o,x)/A)$.
We claim that on the set where $\zeta_A>0$,
\begin{equation}\label{moving}
 \heat\zeta_A+2\frac{|\nabla\zeta_A|^2}{\zeta_A}
 \le \frac{C_o}{A}+\frac{C}{A^2}:=e_A
\end{equation}
in the support sense, where $C_o$ is independent of $A$.

To prove the claim, let $\gamma$ be a unit speed minimizing geodesic from $o$
to $x$ of length $d=d_q(o,x)\ge A$. Take parallel unit vector fields
$E_1,\ldots,E_{n-1}$ along $\gamma$ which, together with $\dot\gamma$,
form an orthonormal frame. Let $\beta$ be a smooth function with
$\beta(0)=0$ and $\beta=1$ on $[1,\infty)$. Varying $\gamma$ in the
directions $\beta E_i$ and $(u/d)\dot\gamma$, $0\le u\le d$, by
the exponential map of $g(q)$ gives a family of curves from $o$ to
points in normal coordinates at $x$. Computing the lengths of these curves with respect to the metrics
at nearby times, we obtain a smooth upper support $\widetilde d$
of the distance at $(x,q)$. Notice that $|\nabla\widetilde d|=1$
at $(x,q)$ and the second variation of length in the radial direction
is zero. By the first and second variation formulas, we have at
$(x,q)$
\[
 \begin{split}
 \partial_q\widetilde d&=-\int_0^d\Ric(\dot\gamma,\dot\gamma)\dd u,\\
 \Delta_q\widetilde d&=\int_0^d
 \big((n-1)(\beta')^2-\beta^2\Ric(\dot\gamma,\dot\gamma)\big)\dd u.
 \end{split}
\]
Combining the above two equalities, we get
\[
 \heat\widetilde d
 =-\int_0^1\big((1-\beta^2)\Ric(\dot\gamma,\dot\gamma)
                     +(n-1)(\beta')^2\big)\dd u\ge-C_o.
\]
Here we have used the fact that the balls $B_q(o,1)$ are contained
in a fixed compact set, on which $|\Ric|$ is bounded for $0\le q\le1$.
Since $\zeta'\le0$, $\zeta(\widetilde d/A)$ is a
lower support of $\zeta_A$ satisfying \eqref{moving}. In particular,
it can be used at a positive maximum point of a product of $\zeta_A$
and a smooth function.

Let $w$ be a bounded $C^{2,1}$ function on $M\times[s,t]$ such
that $\heat w\le0$ and $w(\cdot,s)\le0$.
We claim that
\[
 w-B(1-\zeta_A)-B(e_A+\eps)(q-s)\le0
\]
for any $B>\|w\|_\infty$ and $\eps>0$.
Indeed, a positive maximum must occur where $\zeta_A>0$ and $q>s$.
Replacing $\zeta_A$ there by its lower support preserves the maximum,
whereas the heat operator of the resulting function is at most
$-B\eps$. Letting $A\to\infty$ and then $\eps\to0$, we obtain
$w\le0$. In particular, $C_o$ does not enter the estimates below.
Taking $w=1-P_{s,q}1$ and using \eqref{dual}, we get $P_{s,t}1=1$.

Let $u=P_{s,q}f$ and $X=|\nabla u|^2$. By the Bochner formula and
\eqref{rf}, we have
\begin{equation}\label{evol}
 \heat X=-2|\Hess u|^2,\qquad
 \heat\Delta u=2\ip{\Ric}{\Hess u},\qquad
 \heat R=2|\Ric|^2.
\end{equation}
Here the derivatives are taken with respect to $g(q)$. We first show
that $X$ is bounded. Without loss of generality, we may assume
$|u|\le1$. A direct computation gives
\begin{equation}\label{bernstein}
 \begin{split}
 \heat\big((32+u^2)X\big)
 &=-2(32+u^2)|\Hess u|^2-2X^2-4u\ip{\nabla u}{\nabla X}\\
 &\le-64|\Hess u|^2-2X^2+8X|\Hess u|\\
 &\le-48|\Hess u|^2-X^2.
 \end{split}
\end{equation}
Set $F=(32+u^2)X$. If the positive maximum of $\zeta_AF$ on
$M\times[s,t]$ is achieved at $(x_0,q_0)$ with $q_0>s$, then at
$(x_0,q_0)$,
\[
 0\le\heat(\zeta_AF)
 \le -c\zeta_A F^2+
 F\left(\heat\zeta_A+2\frac{|\nabla\zeta_A|^2}{\zeta_A}\right).
\]
Thus $\zeta_AF\le C e_A$ at $(x_0,q_0)$. If $q_0=s$, the maximum
is bounded by $33\|\nabla_s f\|_\infty^2$. Letting $A\to\infty$,
we see that $X$ is bounded. Since $|\nabla X|^2\le4X|\Hess u|^2$,
we have $\heat\sqrt{X+\eps}\le0$ by \eqref{evol}. Applying the
maximum principle to the bounded function
$\sqrt{X+\eps}-P_{s,q}\sqrt{|\nabla_s f|^2+\eps}$ and letting
$\eps\to0$ gives \eqref{forwardgrad}.

Next, we prove \eqref{forwardlap}. Since $P_{s,t}1=1$, the result
is clear when $f$ is a constant. Otherwise, by multiplying $f$ by a
constant, we may assume that $L=\|\nabla_s f\|_\infty=1$.
For any $b>0$, set
\[
 F_\pm=\pm\Delta u+bX-\frac{R}{b},\qquad
 w_\pm=\left(F_\pm-b-\frac{R_0}{b}\right)_+ .
\]
By \eqref{forwardgrad}, $X\le1$. On the set where $w_\pm>0$,
we have $w_\pm\le\pm\Delta u$. It follows from \eqref{evol} that
\[
 \heat w_\pm\le 2|\Ric||\Hess u|-2b|\Hess u|^2
                -\frac{2}{b}|\Ric|^2
 \le -\frac{b}{n}w_\pm^2.
\]
At a positive maximum point of $(q-s)\zeta_A w_\pm$ on $M\times[s,t]$,
arguing as in the estimate of $\zeta_A F$ above, we get
\[
 (q-s)\zeta_Aw_\pm\le\frac nb(1+(t-s)e_A).
\]
Letting $A\to\infty$, we obtain
$|\Delta_tu|\le b+2R_0/b+n/(b(t-s))$. Taking $b=(t-s)^{-1/2}$, we get the second estimate in
\eqref{forwardlap}. Integrating $|\partial_q u|=|\Delta_q u|\le
C(q-s)^{-1/2}$ from $s$ to $t$, we obtain the last estimate.

For a bounded Lipschitz function $f$ with Lipschitz constant $L$,
we first multiply $f$ by a distance cut-off function on
$B_s(o,2A)$ which is one on $B_s(o,A)$ and has Lipschitz constant
$2/A$. The product has Lipschitz constant at most
$L+2\|f\|_\infty/A$. Smooth approximation in coordinate balls on
this compact set increases this constant by $o(1)$ as $A\to\infty$.
Indeed, we can first choose coordinate balls in which the metric
is as close to the Euclidean metric as we wish. Having fixed a
subordinate partition of unity, we then take the errors of the
local smooth approximations sufficiently small compared with the
gradients of the functions in the partition. By bounded convergence
and local parabolic estimates for $t>s$, we obtain \eqref{forwardlap}.

Finally, for smooth compactly supported data, the same argument
applied to $\zeta_Aw_\pm$ gives
$\sup\zeta_A w_\pm\le\max\{\|\Delta_s f\|_\infty,ne_A/b\}$.
Thus $\Delta u$ is bounded up to the initial time. Restoring the original
Lipschitz constant of $f$, by \eqref{evol} we have
\[
 \heat\left(\pm\Delta u+bX-\frac{R}{4b}\right)
       =-2b\left|\Hess u\mp\frac{\Ric}{2b}\right|^2.
\]
Therefore, by the maximum principle,
\[
 \begin{split}
 |\Delta_tu-P_{s,t}\Delta_s f|
 &\le b(P_{s,t}|\nabla_s f|^2-|\nabla_tu|^2)
       +\frac{R(\cdot,t)-P_{s,t}R(\cdot,s)}{4b}\\
 &\le b\|\nabla_s f\|_\infty^2+\frac{R_0}{2b}.
 \end{split}
\]
Taking the infimum over $b>0$, we obtain \eqref{comm}. This completes
the proof of the lemma.
\end{proof}

\begin{lemma}\label{cutoff}
For $A$ sufficiently large, there exists a smooth function
$\chi_A$ on $M\times[0,1]$ with $0\le\chi_A\le1$ such that
$\chi_A=1$ on $B_0(o,A)\times[0,1]$, $\chi_A=0$ outside
$B_0(o,2A)\times[0,1]$ and
\begin{align}
 |\nabla\chi_A|&\le CA^{-1}\chi_A^{3/4},\qquad
 |\heat\chi_A|\le CA^{-2}\sqrt{\chi_A},\label{cut}\\
 |\rev\chi_A|&\le C(A^{-2}+A^{-1}q^{-1/2})\sqrt{\chi_A},
                              \qquad 0<q\le1.\label{cutrev}
\end{align}
In particular,
\begin{equation}\label{mass}
 Q_{s,t}1=1,\qquad
 e^{-R_0(t-s)}\le\int_M \HH\dm_t(x)\le e^{R_0(t-s)}.
\end{equation}
\end{lemma}

\begin{proof}
Take a smooth function $0\le f_A\le1$ on $M$ such that $f_A=1$
on $B_0(o,A)$, $f_A=0$ outside $B_0(o,2A)$ and
$|\nabla_0 f_A|\le C/A$. Such a function is obtained by smoothing
a distance cut-off with transition in $[5A/4,7A/4]$ as above. Let $u_A=P_{0,q}f_A$. By
Lemma~\ref{forward}, we have
\[
 |u_A-f_A|\le C/A,\qquad |\nabla u_A|\le C/A,\qquad
 |\Delta u_A|\le C/(A\sqrt q).
\]
Choose a smooth function $0\le\eta\le1$ with $\eta=0$ on $[0,1/4]$
and $\eta=1$ on $[3/4,1]$. Let $\chi_A=\eta^4(u_A)$. For $A$ sufficiently large, $C/A<1/4$.
Hence $\chi_A=1$ on $B_0(o,A)$ and $\chi_A=0$ outside $B_0(o,2A)$
for any $q\in[0,1]$. Denote $F=\eta^4$. Since $|F'|\le CF^{3/4}$ and
$|F''|\le C\sqrt F$, the formulas
\[
 \heat\chi_A=-F''(u_A)|\nabla u_A|^2,\qquad
 \rev\chi_A=2F'(u_A)\Delta u_A+F''(u_A)|\nabla u_A|^2
\]
give \eqref{cut} and \eqref{cutrev}. Moreover, by
\eqref{test} and \eqref{dual},
\[
 |Q_{s,t}\chi_A(\cdot,t)-\chi_A(\cdot,s)|
 \le C\int_s^t(A^{-2}+A^{-1}q^{-1/2})\dd q\le C/A.
\]
Letting $A\to\infty$, we get $Q_{s,t}1=1$. The second assertion in
\eqref{mass} follows from \eqref{dual}.
\end{proof}

\subsection*{Passage to the limit}
We shall use \eqref{test} in integral form for bounded $C^{2,1}$
functions $b$ with bounded gradient, provided the corresponding
$\heat b$ or $\rev b$ is bounded. Indeed, we first apply \eqref{test} to $\chi_A b$. Integrating
with respect to $q$ and using \eqref{cut} and \eqref{cutrev},
we see that the error terms are bounded in absolute value by
\[
 C\big(\|b\|_\infty+\|\nabla b\|_\infty\big)
       \int_s^t\big(A^{-2}+A^{-1}(1+q^{-1/2})\big)\dd q .
\]
Since $q^{-1/2}$ is integrable at $q=0$, the right-hand side tends
to zero as $A\to\infty$ even when $s=0$. Applying the bounded
convergence theorem to the remaining terms, we get the desired
formulas. By the reproducing property, the same formulas hold after
composition with a fixed evolution operator.

Finally, we point out the following fact which will be used in the
proof of Proposition~\ref{entropyprop}. Write $\Pi_{a,b}$ for $Q_{a,b}$ or $P_{1-b,1-a}$, with
$\Pi_{a,a}=\mathrm{Id}$. If $f_j$ are uniformly bounded continuous
functions converging locally uniformly to $f$, then
\begin{equation}\label{transitionlimit}
 \Pi_{a_j,b_j}f_j(x_j)\longrightarrow\Pi_{a,b}f(x)
 \quad\text{if}\quad
 (x_j,a_j,b_j)\longrightarrow(x,a,b),\quad 0\le a_j\le b_j\le1.
\end{equation}
For $a<b$, the probability densities relative to $d\mu_0$ converge
locally uniformly by the kernel convergence above. Since the limiting measure has total mass one, for any $\eps>0$
we can choose a compact set $E$ on which its mass is greater than
$1-\eps$. For $j$ sufficiently large, the mass of $M\setminus E$
is then less than $2\eps$. This proves \eqref{transitionlimit}
when $a<b$. When $a=b$, we choose a smooth
cut-off supported in an arbitrarily small neighborhood of $x$ and
equal to one near $x$. By \eqref{test} its image under
$\Pi_{a_j,b_j}$ differs from the cut-off by at most $C(b_j-a_j)$,
where $C$ depends on this fixed cut-off and the flow there. Hence the measures converge weakly to the unit point mass at $x$,
which gives \eqref{transitionlimit} in this case.

\section{Distance distortion under the Ricci flow}\label{secdistance}

\subsection*{An integral bound with the earlier point fixed}
In order to prove Theorem~\ref{distthm}, we first estimate the
integral of $|\Ric|$ with respect to the heat kernel. If we fix
the later point $(x,t)$, it follows readily from \eqref{evol} that
\[
 2\int_s^t P_{q,t}\big(|\Ric|^2(\cdot,q)\big)(x)\dd q\le R(x,t)+R_0\le2R_0.
\]
Indeed, on a relatively compact domain $\Omega$ with smooth
boundary, let $w$ be the solution of $\heat w=2|\Ric|^2$ with zero
parabolic boundary values on $\Omega\times[s,t]$. By the maximum
principle, $w\le R+R_0$. Letting $\Omega$ exhaust $M$, we obtain
the above inequality.

We are interested in the integral with the earlier point $(y,s)$
fixed. In this case both $R$ and $H(\cdot,q;y,s)$ satisfy forward
parabolic equations. We shall make use of the following estimate.

\begin{proposition}\label{ricprop}
For any $y\in M$ and $0\le s<t\le1$, we have
\begin{align}
 \int_{(s+t)/2}^t\!\!\int_M H(z,q;y,s)|\Ric|^2(z,q)\dm_q(z)\dd q
       &\le CR_0,\label{richalf}\\
 \int_s^t\!\!\int_M H(z,q;y,s)|\Ric|(z,q)\dm_q(z)\dd q
       &\le C\sqrt{R_0(t-s)}.\label{ricfull}
\end{align}
\end{proposition}

\begin{proof}
Let $v(z,q)=H(z,q;y,s)$, $f=\ln v$ and $\tau=t-s$. For $q>s$,
$v$ is positive by the strong maximum principle. Let $\chi=\chi_A$
be the cut-off function in Lemma~\ref{cutoff}. For simplicity, we write
\[
 I=\int_M\chi v|\nabla f|^2\dm_q,\quad
 I_1=\int_M\sqrt\chi\, v|\nabla f|^2\dm_q,\quad
 J=\int_M\chi v|\Hess f|^2\dm_q.
\]
Notice that both $\chi$ and $\sqrt\chi$ are smooth and have compact
support. Since $\nabla v=v\nabla f$, integrating by parts and using
\eqref{mass}, we have
\[
 \begin{split}
 I\le I_1
 &=-\int_M\sqrt\chi\,v\Delta f\dm_q
       -\int_M v\ip{\nabla\sqrt\chi}{\nabla f}\dm_q\\
 &\le \sqrt{neJ}+\frac{C}{A}\sqrt{I_1},
 \end{split}
\]
where we have used $|\nabla\sqrt\chi|\le CA^{-1}\chi^{1/4}$. Hence
\begin{equation}\label{tracef}
 I\le I_1\le C\big(\sqrt J+A^{-2}\big).
\end{equation}

As $\heat f=|\nabla f|^2$, the Bochner formula gives
\[
 \heat|\nabla f|^2=-2|\Hess f|^2+
                   2\ip{\nabla f}{\nabla|\nabla f|^2}.
\]
Since $\heat v=0$ and $\nabla v=v\nabla f$, it follows that
$\heat(v|\nabla f|^2)=-2v|\Hess f|^2$.
Multiplying both sides by $\chi$ and integrating over $M$, we get
\begin{equation}\label{fisher}
 I'+2J=\int_M v|\nabla f|^2(\rev\chi-R\chi)\dm_q.
\end{equation}
Let $0\le\rho(q)\le1$ be a smooth function such that $\rho=0$ for
$q\le s+\tau/4$, $\rho=1$ for $q\ge s+\tau/2$ and
$|\rho'|\le C\sqrt\rho/\tau$. On the support of $\rho$ we have
$q\ge\tau/4$. Combining \eqref{cutrev}, \eqref{tracef} and
\eqref{fisher}, we obtain
\[
 (\rho I)'+2\rho J\le\frac{C\sqrt\rho}{\tau} I_1
      \le \rho J+\frac{C}{\tau^2}.
\]
Integrating the above inequality from $s+\tau/4$ to $q$, where
$s+\tau/2\le q\le t$, we obtain
\begin{equation}\label{half}
 \sup_{(s+t)/2\le q\le t}I(q)+\int_{(s+t)/2}^t J(q)\dd q
       \le \frac{C}{\tau}.
\end{equation}

Next we estimate the integral in \eqref{richalf}. By \eqref{evol}
and integration by parts, we have
\begin{equation}\label{intR}
 \begin{split}
 \frac{d}{dq}\int_M\chi Rv\dm_q
 &=2\int_M\chi v|\Ric|^2\dm_q-\int_M\chi R^2v\dm_q\\
 &\quad+\int_M R\big(v\rev\chi+2\chi\Delta v
              +2\ip{\nabla\chi}{\nabla v}\big)\dm_q.
 \end{split}
\end{equation}
Here we have used $\int_M\chi v\Delta R\dm_q
=\int_M R\Delta(\chi v)\dm_q$. In view of the identity
$\Delta v=v(\Delta f+|\nabla f|^2)$, the Cauchy--Schwarz inequality
gives
\[
 \int_M\chi|\Delta v|\dm_q\le\sqrt{neJ}+I,\qquad
 \int_M|\nabla\chi||\nabla v|\dm_q\le CA^{-1}\sqrt I.
\]
On $I_*=[(s+t)/2,t]$, \eqref{half} gives
$\int_{I_*}\sqrt J\dd q\le(\tau\int_{I_*}J\dd q)^{1/2}\le C$ and
$\int_{I_*}I\dd q\le C$. In particular, letting $A\to\infty$ and
applying Fatou's lemma, we get
$\int_{I_*}\int_M|\Delta_qv|\dm_q\dd q\le C$.
On the other hand, by Lemma~\ref{cutoff} and \eqref{mass},
\[
 \int_{I_*}\!\!\int_M v|\rev\chi|\dm_q\dd q
 \le C\big(\tau A^{-2}+\sqrt\tau A^{-1}\big),\qquad
 \left|\int_M\chi Rv\dm_q\right|\le eR_0 .
\]
Since $R_0\le1$, we also have
$\int_{I_*}\int_M\chi R^2v\dm_q\dd q\le eR_0^2\tau\le eR_0$.
Integrating \eqref{intR} over $I_*$ and combining the above
estimates, we obtain
\[
 \int_{(s+t)/2}^t\!\!\int_M\chi v|\Ric|^2\dm_q\dd q\le CR_0.
\]
Letting $A\to\infty$ and using Fatou's lemma again, we obtain
\eqref{richalf}.

Finally, for $t_j=s+2^{-j}\tau$, $j=0,1,2,\ldots$, by the
Cauchy--Schwarz inequality, \eqref{richalf} and \eqref{mass}, we have
\[
 \int_{t_{j+1}}^{t_j}\!\!\int_M v|\Ric|\dm_q\dd q
 \le (CR_0)^{1/2}\big(e(t_j-t_{j+1})\big)^{1/2}.
\]
Summing over $j$ gives \eqref{ricfull}.
\end{proof}

\subsection*{Gradient and displacement for the backward equation}
For a solution $u$ of \eqref{backeq}, the evolution equation of
$|\nabla u|^2$ contains the term $4\Ric(\nabla u,\nabla u)$.
We will use Proposition~\ref{ricprop} to deal with this term.

\begin{lemma}\label{qgradlemma}
Let $f$ be a smooth bounded function on $M$ with $|\nabla_t f|$
bounded. Then
\begin{equation}\label{qgrad}
 |\nabla_s Q_{s,t}f|^2\le e^{C\sqrt{R_0(t-s)}}Q_{s,t}|\nabla_t f|^2.
\end{equation}
\end{lemma}

\begin{proof}
Put $B=|\Ric|$. Since $Q_{b,q}\le e^{R_0(q-b)}P^*_{b,q}$
on nonnegative functions, \eqref{ricfull} gives
\begin{equation}\label{kato}
 \mathcal K(s,t):=\sup_{\substack{x\in M\\s\le b<t}}
      \int_b^t Q_{b,q}B(\cdot,q)(x)\dd q\le C\sqrt{R_0(t-s)}.
\end{equation}
Let $u(\cdot,q)=Q_{q,t}f$ and $X=|\nabla u|^2$. Since
$\rev u^2=2X$, we have
\begin{equation}\label{gradenergy}
 2\int_b^t Q_{b,q}X(\cdot,q)\dd q\le\|f\|_\infty^2.
\end{equation}
To see this, on each relatively compact domain with smooth boundary
we compare
$\|f\|_\infty^2-u^2$ with the solution of $\rev w=-2X$ with zero
final and lateral boundary values. Then \eqref{gradenergy} follows
by taking an exhaustion of $M$. In particular, we do not need to
assume that $X$ is bounded.

Fix $\eps>0$. Set
\[
 v(\cdot,q)=Q_{q,t}|\nabla_t f|^2+\eps,\qquad
 F=\frac{X^2}{v^2}.
\]
At the points where $X>0$, by the Bochner formula, we have
\[
 \rev X=2|\Hess u|^2+4\Ric(\nabla u,\nabla u)
       \ge\frac{|\nabla X|^2}{2X}-4BX.
\]
Denote $\xi=\nabla\ln X$ and $\eta=\nabla\ln v$. Since $\rev v=0$,
a direct computation gives
\begin{equation}\label{square}
 \begin{split}
 \frac{\rev F}{F}
 &\ge -8B+3|\xi|^2-8\ip{\xi}{\eta}+6|\eta|^2\\
 &=-8B+2|\xi-\eta|^2+|\xi-2\eta|^2
 \ge -8B+\frac{|\nabla F|^2}{2F^2}.
 \end{split}
\end{equation}
We now fix $0<s<t$. Taking $\chi=\chi_A$ as in
Lemma~\ref{cutoff}, for $s\le q\le t$ we have
\begin{align*}
 \rev(\chi F)
 &\ge-8B\chi F+F\rev\chi+\frac{\chi}{2F}|\nabla F|^2
       +2\ip{\nabla\chi}{\nabla F}\\
 &\ge-8B\chi F-\left(|\rev\chi|+
                      2\frac{|\nabla\chi|^2}{\chi}\right)F\\
 &\ge-8B\chi F-\delta_A\sqrt\chi\,F,
\end{align*}
where $\delta_A=C(A^{-2}+A^{-1}s^{-1/2})$. The last inequality
also holds at the zeros of $\chi F$, as is seen directly from
$\chi F=(\sqrt\chi\,X/v)^2$ with the cut-off in Lemma~\ref{cutoff}.

Let $M_A=\sup_{M\times[s,t]}\chi F$. Since $\chi$ has compact
support in space, $M_A<\infty$. The reason for considering the square
of $X/v$ in \eqref{square} is that
\[
 \sqrt\chi\,F=\sqrt{\chi F}\,\frac{X}{v}\le
                   \frac{\sqrt{M_A}}{\eps}X.
\]
For $s\le b<t$, applying the second identity in \eqref{test} to
$\chi F$ on $[b,t]$ and noticing that $F(\cdot,t)\le1$, we obtain
from \eqref{kato} and \eqref{gradenergy} that
\[
 \chi F(\cdot,b)\le 1+8\mathcal K(s,t)M_A+
                 \frac{\delta_A}{2\eps}\sqrt{M_A}\|f\|_\infty^2 .
\]
Taking the supremum and putting $z_A=\sqrt{M_A}$, we obtain
\[
 (1-8\mathcal K(s,t))z_A^2
     \le 1+\frac{\delta_A\|f\|_\infty^2}{2\eps}z_A .
\]
Suppose first that $8\mathcal K(s,t)\le1/2$. Solving the above
quadratic inequality for $z_A$, we see that $z_A$ is bounded
independently of $A$ for fixed $s>0$ and $\eps>0$. Since
$\delta_A\to0$ as $A\to\infty$, we have
$\limsup_{A\to\infty} M_A\le(1-8\mathcal K(s,t))^{-1}$.
Since $\chi_A$ is identically one on any given compact set for
$A$ sufficiently large, we obtain at time $s$
\[
 X\le (1-8\mathcal K(s,t))^{-1/2}
                  \big(Q_{s,t}|\nabla_t f|^2+\eps\big).
\]
Letting $\eps\to0$ and using $(1-8\mathcal K)^{-1/2}\le
e^{8\mathcal K}$, we obtain \eqref{qgrad} in this case.

In general, by \eqref{kato} we may partition $[s,t]$ into $N=N(n)$
equal intervals on each of which the smallness condition holds.
Starting from the last interval, we apply the above estimate
successively. At each subdivision point it gives a bounded gradient,
so we may proceed to the preceding interval. By the reproducing property of $Q$, we obtain \eqref{qgrad}, since the sum of the
exponents is bounded by $C\sqrt{N R_0(t-s)}$.
Finally, we let $s\downarrow0$ with $t$ fixed. Both $Q_{s,t}f$ and $Q_{s,t}|\nabla_t f|^2$ are locally
smooth up to $s=0$, which proves \eqref{qgrad} there as well.
\end{proof}

\begin{lemma}\label{qdisplemma}
Let $f$ be a bounded Lipschitz function on $(M,g(t))$. Then
\begin{equation}\label{qdisp}
 \Lip_{g(s)}Q_{s,t}f\le e^{C\sqrt{R_0(t-s)}}\Lip_{g(t)}f,\qquad
 \|Q_{s,t}f-f\|_\infty\le C\sqrt{t-s}\,\Lip_{g(t)}f .
\end{equation}
\end{lemma}

\begin{proof}
By the approximation used in Lemma~\ref{forward}, now at time $t$,
we may assume that $f$ is smooth. Denote
$L=\Lip_{g(t)}f$ and $u(\cdot,q)=Q_{q,t}f$. The first inequality
follows from Lemma~\ref{qgradlemma} and \eqref{mass}. To prove the second one,
notice that by \eqref{forwardlap} and \eqref{comm}, for any
$b\in C^\infty_0(M)$,
\begin{equation}\label{Pdelta}
 |P_{q,t}\Delta_q b|\le |\Delta_tP_{q,t}b|
       +\sqrt{2R_0}\|\nabla_q b\|_\infty
       \le\frac{C}{\sqrt{t-q}}\|\nabla_q b\|_\infty.
\end{equation}
To compare $u(\cdot,s)$ with $f$, we first estimate the difference
between $P_{s,t}u(\cdot,s)$ and $f$. Taking $b=\chi_Au$ in the
first identity in \eqref{test} and using $\heat=\rev-2\Delta_q$
and $\rev u=0$, we get
\[
 \frac{d}{dq}P_{q,t}(\chi_Au)
 =P_{q,t}\big(u\rev\chi_A+2\ip{\nabla\chi_A}{\nabla u}\big)
                -2P_{q,t}\Delta_q(\chi_Au).
\]
By Lemma~\ref{cutoff}, the integral of the absolute value of the first
term on the right-hand side from $s$ to $t$ is bounded by
$C(\|f\|_\infty+L)/A$. Applying \eqref{Pdelta} to the last term, we get
\[
 |P_{q,t}\Delta_q(\chi_Au)|\le
   \frac{C}{\sqrt{t-q}}\big(L+A^{-1}\|f\|_\infty\big).
\]
Integrating with respect to $q$ from $s$ to $t$ and then letting
$A\to\infty$, we get
$|f-P_{s,t}u(\cdot,s)|\le CL\sqrt{t-s}$. On the other hand,
by \eqref{forwardlap},
\[
 |P_{s,t}u(\cdot,s)-u(\cdot,s)|
        \le C\sqrt{t-s}\,\Lip_{g(s)}u(\cdot,s)\le CL\sqrt{t-s}.
\]
Combining the above two estimates, we obtain \eqref{qdisp}.
\end{proof}

\begin{proof}[Proof of Theorem~\ref{distthm}]
Fix $x,y\in M$. Let $f(z)=\min\{d_s(x,z),A\}$ with $A>d_s(x,y)$.
By Lemma~\ref{forward}, we have
\[
 d_s(x,y)=f(y)-f(x)\le P_{s,t}f(y)-P_{s,t}f(x)+C\sqrt{t-s}
                    \le d_t(x,y)+C\sqrt{t-s}.
\]
Similarly, choosing $f(z)=\min\{d_t(x,z),A\}$ with $A>d_t(x,y)$
and applying Lemma~\ref{qdisplemma}, we get
\[
 d_t(x,y)\le Q_{s,t}f(y)-Q_{s,t}f(x)+C\sqrt{t-s}
       \le e^{C\sqrt{R_0(t-s)}}d_s(x,y)+C\sqrt{t-s},
\]
which completes the proof of Theorem~\ref{distthm}.
\end{proof}

\section{A Harnack inequality, volume comparison and compactness}\label{sechar}

In this section, we first derive a Harnack inequality for solutions
of the forward and backward heat equations. As an application, we
obtain the volume doubling property of $(M,g(t))$ for every
$t\in[0,1]$ and prove Theorem~\ref{compact}.

For convenience, we introduce the following notation. For
$0\le a<b\le1$, let
\[
 (\widetilde g(q),\U_{a,b})=(g(q),Q_{a,b})
 \quad\text{or}\quad
 (\widetilde g(q),\U_{a,b})=(g(1-q),P_{1-b,1-a}).
\]
When dealing with $\U$, we denote by $\nabla_q$, $\Delta_q$ and
$\widetilde d_q$ the gradient, the Laplacian and the distance with
respect to $\widetilde g(q)$, respectively.
Set $\U_{a,a}=\mathrm{Id}$ and $\mathcal D=\partial_q+\Delta_q$ in
these variables. In either case, we have $\U_{a,b}1=1$ and
$\mathcal D(\U_{q,b}f)=0$. Moreover, by \eqref{forwardgrad}
and \eqref{qgrad}, for any smooth bounded function $f$ with
bounded gradient, we have
\begin{equation}\label{unified}
 |\nabla_a\U_{a,b}f|^2\le M(b-a)\U_{a,b}|\nabla_b f|^2,
 \qquad M(h)=\exp(C\sqrt{R_0h}).
\end{equation}
For $P$ we may take $M=1$ by \eqref{forwardgrad} and Jensen's
inequality. In both cases we shall use
\eqref{test} in the integral form
\[
 \U_{a,d}F_d-\U_{a,c}F_c
     =\int_c^d \U_{a,q}\mathcal D F_q\dd q,
       \qquad a\le c<d\le b,
\]
under the conditions given at the end of Section~\ref{secpre}.
For $P$ this follows by replacing $q$ by $1-q$.

\Needspace{13\baselineskip}
\begin{proposition}\label{entropyprop}
Let $0\le f\le A$ be measurable. Write $U=\U_{a,b}$, $k=b-a$ and
$\Ent_U(f)=U(f\ln f)-(Uf)\ln(Uf)$, with $0\ln0=0$.
Then, at each point where $Uf>0$, we have
\begin{equation}\label{entropygrad}
 k\frac{|\nabla_a Uf|^2}{Uf}\le
         \exp\!\big(C(R_0 k)^{1/3}\big)\Ent_U(f).
\end{equation}
If $U=P_{1-b,1-a}$, the coefficient of $\Ent_U(f)$ in
\eqref{entropygrad} can be taken to be one. In particular, the
following gradient estimate of Hamilton type holds (cf.~\cite{Ham})
\begin{equation}\label{ham}
 |\nabla_a\ln Uf|^2\le\frac Ck\ln\frac A{Uf}.
\end{equation}
\end{proposition}

\begin{proof}
We first assume that $f$ is smooth with bounded gradient and
$f\ge\eps>0$. Put
\[
 u_q=\U_{q,b}f,\qquad w_q=\ln u_q,\qquad Y_q=|\nabla_q w_q|^2 .
\]
By \eqref{unified} and $u_q\ge\eps$, both $|\nabla u_q|$ and $Y_q$
are uniformly bounded on $M\times[a,b]$. A direct computation
shows that $\mathcal D w_q=-Y_q$ and $\mathcal D(u_qw_q)=u_qY_q$.
Fix $x\in M$. Applying \eqref{test} to $u_qw_q$ on $[a,a+L]$,
where $0<L\le k$, we obtain
\begin{equation}\label{entropyint}
 E(L):=\int_a^{a+L}\U_{a,q}(u_qY_q)(x)\dd q
 =\U_{a,a+L}(u_{a+L}w_{a+L})(x)-u_a(x)w_a(x).
\end{equation}
In particular, $E(k)=\Ent_U(f)(x)$.

We first consider the case $U=P_{1-b,1-a}$. By \eqref{forwardgrad}
and the Cauchy--Schwarz inequality, we have
\[
 |\nabla_a u_a|^2\le\big(\U_{a,q}|\nabla_q u_q|\big)^2
        \le u_a\,\U_{a,q}(u_qY_q).
\]
Integrating the above inequality with respect to $q$ from $a$
to $b$ and using \eqref{entropyint}, we obtain \eqref{entropygrad}
with coefficient one.

We now consider the case $U=Q_{a,b}$. Notice that a direct
application of \eqref{unified} gives an upper bound for
$|\nabla_a u_a|^2$ in terms of $Q_{a,q}(u_q^2Y_q)$, whereas the
integrand in \eqref{entropyint} is $Q_{a,q}(u_qY_q)$. In order
to obtain the latter expression, we apply \eqref{unified} to
$\ln u$ on a shorter interval and use the equation satisfied by $u$.

For this purpose, let $m=a+L/2$. For $0<\theta\le1/2$, set
\[
 \sigma(q)=q+\theta\min\{q-a,a+L-q\},\qquad
 v_q=Q_{q,\sigma(q)}w_{\sigma(q)},\qquad a\le q\le a+L .
\]
Then $v_a=w_a$, $v_{a+L}=w_{a+L}$ and
$|\nabla v_q|^2\le M(\theta L)Q_{q,\sigma(q)}Y_{\sigma(q)}$.
We claim that, for $q\in(a,m)\cup(m,a+L)$,
\begin{equation}\label{sigma}
 \mathcal D v_q=-\sigma'(q) Q_{q,\sigma(q)}Y_{\sigma(q)}
        \le -\frac{\sigma'(q)}{M(\theta L)}|\nabla v_q|^2.
\end{equation}

To prove the claim, fix $q_0$ in either of the above intervals
and choose $r_*$ such that $q_0<r_*<\sigma(q_0)$. We keep $r_*$
fixed. On a sufficiently small closed interval about $q_0$,
both $r_*-q$ and $\sigma(q)-r_*$ have a positive lower bound.
Applying \eqref{test} to $w$ on $[r_*,\sigma(q)]$ and then
applying $Q_{q,r_*}$ to both sides, we get
\begin{equation}\label{fixedsplit}
 v_q=Q_{q,r_*}w_{r_*}-\int_{r_*}^{\sigma(q)}Q_{q,r}Y_r\dd r .
\end{equation}
For each fixed $r\in[r_*,a+L]$, we have $\mathcal D(Q_{q,r}Y_r)=0$.
Since $Y$ is bounded and $r-q\ge r_*-q$, the interior estimates
for the heat equation give local bounds for the first time
derivative and the first two spatial derivatives of $Q_{q,r}Y_r$,
uniformly in $r$. Moreover, $Q_{q,r}Y_r$ is continuous in $r$ by
\eqref{transitionlimit}. Thus we may differentiate under the
integral sign in \eqref{fixedsplit}. Applying $\mathcal D$ to
both sides, we see that only the term arising from the upper
limit of integration remains. This proves the equality in
\eqref{sigma}. The inequality follows from \eqref{unified} and
$\sigma'(q)>0$.

Since $m<\sigma(m)$, we may also choose $r_*$ between $m$ and
$\sigma(m)$. It follows from \eqref{fixedsplit} that $v_q$ is
continuous at $m$. At $a$ and $a+L$, we use the fact that
\[
 v_q-w_q=-\int_q^{\sigma(q)}Q_{q,r}Y_r\dd r,\qquad
 \|v_q-w_q\|_\infty\le(\sigma(q)-q)\sup_r\|Y_r\|_\infty .
\]
Hence $v_q$ tends locally uniformly to $w_a$ and $w_{a+L}$ as
$q\to a$ and $q\to a+L$, respectively. On each of the two open
intervals, $|\nabla v_q|$ and $|\mathcal D v_q|$ are uniformly
bounded. Combining \eqref{sigma} with $\mathcal D u_q=0$ and
completing the square, we have
\[
 \begin{split}
 \mathcal D(u_qv_q)
 &\le-\frac{\sigma'(q)}{M(\theta L)}u_q|\nabla v_q|^2
                  +2\ip{\nabla u_q}{\nabla v_q}\\
 &\le \frac{M(\theta L)}{\sigma'(q)}u_qY_q.
 \end{split}
\]
We apply \eqref{test} to $u_qv_q$ on closed subintervals of
$(a,m)$ and $(m,a+L)$, respectively, and pass to the endpoints
by \eqref{transitionlimit} and bounded convergence. Adding the
two inequalities, we see that the terms at $m$ cancel by
continuity. Since $\sigma'=1+\theta$ on $(a,m)$ and
$\sigma'=1-\theta$ on $(m,a+L)$, it follows from
\eqref{entropyint} that
\[
 E(L)\le M(\theta L)
 \left(\frac{E(L/2)}{1+\theta}
      +\frac{E(L)-E(L/2)}{1-\theta}\right).
\]
It follows that
\[
 2\theta E(L/2)\le
  \left(\theta+\theta^2+(1-\theta^2)
               \big(1-M(\theta L)^{-1}\big)\right)E(L).
\]
Using $1-M(\theta L)^{-1}\le C\sqrt{R_0\theta L}$ and dividing by
$\theta L$, we obtain
\[
 \frac{E(L/2)}{L/2}\le
 \left(1+\theta+C\sqrt{\frac{R_0L}{\theta}}\right)\frac{E(L)}L .
\]
If $R_0>0$, we take $\theta=(R_0L)^{1/3}/2$ so that
$\theta$ and $\sqrt{R_0L/\theta}$ are of the same order. If $R_0=0$,
we let $\theta\to0$. In either case, we obtain
\begin{equation}\label{halfentropy}
 \frac{E(L/2)}{L/2}\le
         \big(1+C(R_0L)^{1/3}\big)\frac{E(L)}L .
\end{equation}
By \eqref{transitionlimit} at $q=a$,
$E(L)/L\to u_a(x)Y_a(x)$ as $L\to0$. Iterating \eqref{halfentropy}
with $L=2^{-j}k$, $j\ge0$, we have
\[
 \frac{|\nabla_a u_a|^2}{u_a}(x)
 \le \exp\left(C\sum_{j=0}^{\infty}(2^{-j}R_0k)^{1/3}\right)
                     \frac{\Ent_U(f)(x)}k ,
\]
which proves \eqref{entropygrad}.

Finally, for a measurable function $0\le f\le A$, we choose
$f_j\in C^\infty_0(M)$ such that $0\le f_j\le A$ and $f_j\to f$
almost everywhere. Applying \eqref{entropygrad} to $f_j+1/j$ and
letting $j\to\infty$, we obtain \eqref{entropygrad} by bounded
convergence and the interior gradient estimates for the heat
equation, since $b-a>0$. Notice that
$\Ent_U(f)\le(Uf)\ln(A/Uf)$. Thus \eqref{ham} follows immediately
from \eqref{entropygrad}.
\end{proof}

As an application of Proposition~\ref{entropyprop}, we obtain
the following Harnack inequality (cf.~\cite{KS,Wang}). We also
give an exponential integral estimate which will be used in the
proof of the heat kernel bounds.

\begin{corollary}\label{pharnack}
For any $p>1$, $x,y\in M$ and nonnegative measurable $f$,
\begin{equation}\label{power}
 (\U_{a,b}f(x))^p\le
 \exp\left\{\frac{Cp\,\widetilde d_a^2(x,y)}{(p-1)(b-a)}\right\}
                  \U_{a,b}(f^p)(y).
\end{equation}
Moreover, there exist positive constants $c,C$ depending only on $n$
such that
\begin{equation}\label{expmom}
 \U_{a,b}\left(\exp\left\{
     \frac{c\,\widetilde d_b^2(x,\cdot)}{b-a}\right\}\right)(x)\le C.
\end{equation}
\end{corollary}

\begin{proof}
Let $\gamma:[0,1]\to M$ be a minimal geodesic joining $x$ and $y$
with constant speed $\widetilde d_a(x,y)$ with respect to
$\widetilde g(a)$. We first assume that $f$ is bounded above
and below by positive constants. Let $p_r=1+(p-1)r$, $F=f^{p_r}$
and $U=\U_{a,b}$ with $k=b-a$. By \eqref{entropygrad} we have
\[
 \begin{split}
 \frac{d}{dr}\left(\frac1{p_r}\ln UF(\gamma(r))\right)
 &=\frac{p-1}{p_r^2}\frac{\Ent_U(F)}{UF}
            +\frac1{p_r}\ip{\nabla_a\ln UF}{\dot\gamma}\\
 &\ge -\frac{C|\dot\gamma|^2}{(p-1)(b-a)}.
 \end{split}
\]
Here we have used
$|\nabla_a\ln UF|^2\le C\Ent_U(F)/(k\,UF)$ and completed the
square. Integrating from $0$ to $1$, we obtain \eqref{power}.
For a general nonnegative measurable function $f$, we apply
\eqref{power} to $\min\{f,j\}+\eps$ and let $\eps\to0$ and then
$j\to\infty$.

Next, let $f$ be a bounded function with
$\Lip_{\widetilde g(b)}f\le1$. Setting $u_q=\U_{q,b}f$ and using
\eqref{unified}, we have $|\nabla_q u_q|\le C$.
For any $\lambda>0$, \eqref{test} gives
\[
 \frac{d}{dq}\U_{a,q}(e^{\lambda u_q})
 =\lambda^2\U_{a,q}(e^{\lambda u_q}|\nabla_q u_q|^2)
 \le C\lambda^2\U_{a,q}(e^{\lambda u_q}).
\]
Here we first assume that $f$ is smooth and then use the
approximation in Lemma~\ref{forward}. Integrating the above
inequality, we obtain
$U(e^{\lambda f})\le\exp\{\lambda Uf+C\lambda^2(b-a)\}$.
Taking $f=\min\{\widetilde d_b(x,\cdot),A\}$, by
\eqref{forwardlap} and \eqref{qdisp} we have $Uf(x)\le C\sqrt{b-a}$.
Letting $A\to\infty$, applying Chebyshev's inequality and
minimizing the upper bound
$\exp\{-\lambda L\sqrt{b-a}+C\lambda\sqrt{b-a}+C\lambda^2(b-a)\}$
over $\lambda\ge0$, we obtain
\[
 U\left(\mathbf{1}_{\{\widetilde d_b(x,\cdot)>L\sqrt{b-a}\}}\right)(x)
       \le C e^{-cL^2},\qquad L\ge0.
\]
Integrating the above inequality with respect to
$2c'L e^{c'L^2}dL$ for $0<c'<c$ gives \eqref{expmom}.
\end{proof}

\subsection*{Volumes of balls}
We return to the original time variable. Since Corollary~\ref{pharnack} holds for both $P$ and $Q$, the
following volume comparison holds also at $t=0$ and $t=1$.

\Needspace{11\baselineskip}
\begin{lemma}\label{volume}
For any $x,y\in M$, $0\le t\le1$, $0<l\le1$ and $A\ge1$,
\begin{align}
 V_t(x,Al)&\le Ce^{CA^2}V_t(x,l),\label{doubling}\\
 V_t(x,l)&\le Ce^{C d_t(x,y)/l}V_t(y,l).\label{center}
\end{align}
Moreover, if $0\le s<t\le1$ and $l=\sqrt{t-s}$, then
\begin{equation}\label{comparevol}
 C^{-1}V_s(x,l)\le V_t(x,l)\le CV_s(x,l).
\end{equation}
\end{lemma}

\begin{proof}
Fix $t\in[0,1]$. For $q\in[0,1]$ with $q<t$, we take
$U=P_{q,t}$. If $q>t$, we take $U=Q_{t,q}$. In both cases, by
\eqref{dual}, \eqref{mass} and Lemma~\ref{forward}, we have
\begin{equation}\label{lone}
 \int_M Uf\dm_t\le e\int_M f\dm_q,\qquad f\ge0.
\end{equation}
In fact, for $q<t$, we have $P^*_{q,t}1\le e^{R_0(t-q)}$.
For $q>t$, we use $Q_{t,q}\le e P^*_{t,q}$ and $P_{t,q}1=1$.

For $0<l\le1$ and $0<\delta<1/2$, choose $q\in[0,1]$ with
$|t-q|=\delta l^2$. For $f=\mathbf{1}_{B_q(x,l/2)}$, the exponential
moment bound \eqref{expmom} gives $1-Uf(x)\le C\exp(-c/(4\delta))$.
Fix $\delta=\delta(n)$ small enough that $Uf(x)\ge1/2$. By
Theorem~\ref{distthm}, decreasing $\delta$ if necessary, we have
$B_q(x,l/2)\subset B_t(x,l)$. Applying \eqref{power} with $p=2$
and integrating over $B_t(x,Al)$, we obtain
\[
 \begin{split}
 \tfrac14 V_t(x,Al)&\le e^{CA^2/\delta}\int_M Uf\dm_t
 \le e^{1+CA^2/\delta} V_q(x,l/2)\\
 &\le e^{2+CA^2/\delta}V_t(x,l),
 \end{split}
\]
where we have used \eqref{density} in the last inequality. This proves
\eqref{doubling}. Notice that the choice $q>t$ allows us to take $t=0$.

If $d_t(x,y)\le l$, by $B_t(x,l)\subset B_t(y,2l)$ and
\eqref{doubling}, we have $V_t(x,l)\le C V_t(y,l)$. Dividing a minimal
geodesic from $x$ to $y$ into at most $1+d_t(x,y)/l$ segments of
length at most $l$ gives \eqref{center}. Finally, for $l=\sqrt{t-s}$,
by \eqref{dist} we have
\[
 B_s(x,l)\subset B_t(x,Cl),\qquad B_t(x,l)\subset B_s(x,Cl).
\]
Applying \eqref{density} and \eqref{doubling} to the above two
inclusions, we obtain \eqref{comparevol}.
\end{proof}

\subsection*{Pointed compactness}
\begin{proof}[Proof of Theorem~\ref{compact}]
We first obtain a uniform covering bound. Fix $A>0$, $0<\rho\le1$
and a time $t$. Choose a maximal $\rho$-separated set $\{x_j\}$
in $\overline B_t(p,A)$. The balls $B_t(x_j,\rho/2)$ are disjoint
and contained in $B_t(p,A+\rho)$. Since
$B_t(p,A+\rho)\subset B_t(x_j,2A+\rho)$, by \eqref{doubling},
\[
 V_t(p,A+\rho)\le C\exp\!\big(C(1+A/\rho)^2\big)V_t(x_j,\rho/2).
\]
Summing over $j$ and cancelling $V_t(p,A+\rho)$ bounds the number
of points in the net independently of $p$, $t$ and the flow.
By Gromov's pointed compactness theorem
\cite[Theorem 8.1.10]{BBI}, the pointed time slices are precompact.
Every pointed limit is a proper geodesic space.

We next compare balls of the same radius at different times. Fix
$0\le s<t\le1$ and $0\le r\le A$. On the union of the two closed
$r$-balls, \eqref{dist} bounds the distance to $p$ in either metric
by $C(1+A)$. By \eqref{holder}, for any two points $z,w$ of the union,
\[
 |d_t(z,w)-d_s(z,w)|\le C(1+A)\sqrt{t-s}=:\eta .
\]
For each $z\in\overline B_s(p,r)$ choose a point $z'$ in
$\overline B_t(p,r)$ by shortening a minimizing $g(t)$-geodesic
from $p$ to $z$ if necessary. Then $d_t(z,z')\le\eta$. Interchanging $s$ and $t$, we make the same choice for each
point of $\overline B_t(p,r)$. In this way we obtain a
correspondence containing $(p,p)$.
For each pair $(z,z')$ both $d_s(z,z')$ and $d_t(z,z')$ are at most
$2\eta$. Hence its distortion is at most $5\eta$. We obtain
\begin{equation}\label{roottime}
 d_{\GH}^*\big(\mathcal B_s(p,r),\mathcal B_t(p,r)\big)
                 \le C(1+A)\sqrt{|t-s|}.
\end{equation}
For a fixed time, shortening geodesics in the same metric also gives
\[
 d_{\GH}^*\big(\mathcal B_t(p,r),\mathcal B_t(p,r')\big)
                      \le |r-r'|.
\]

Choose a diagonal subsequence converging in the pointed sense at
every rational time in $[0,1]$. For proper geodesic spaces this
implies convergence of the marked closed balls of every fixed
radius, with the ambient distances. To see this, we restrict the pointed approximations on balls of
radius $r+1$ to pairs for which at least one of the two points is
at distance at most $r$ from the corresponding base point. If the
other point lies outside the closed $r$-ball, we move it along a
minimizing geodesic to the boundary of this ball. The distance
moved is at most the approximation error. Thus the distortion of
the resulting correspondences tends to zero.

On each rectangle $[0,1]\times[0,A]$ the last two estimates and a
finite rational grid now show that the marked balls form a uniformly
Cauchy sequence in $d_{\GH}^*$. For each $t$, the covering estimate gives a pointed
subsequential limit $(X_t,d_{X_t},p_t)$. By the preceding argument,
its closed balls are the limits of the corresponding marked
balls of the diagonal subsequence for all radii.
Consequently the same diagonal subsequence works for all $t$ and
all finite $A$. This proves \eqref{pointed}, and
\eqref{limittime} follows from \eqref{roottime}.

Finally, if the initial diameters are at most $D_0$, \eqref{dist}
gives the asserted diameter bound. Taking $A$ larger than this
bound in \eqref{pointed} and forgetting the base points gives the
compact case.
\end{proof}

\section{Gaussian upper and lower bounds of the heat kernel}\label{secgauss}

In this section, we prove \eqref{gaussian}--\eqref{mixed} in
Theorem~\ref{heatthm}. We shall first derive an upper bound in
terms of the volumes of two balls centered at $x$ and $y$,
respectively. We then use the gradient estimate in
Proposition~\ref{entropyprop} to obtain the lower bound.

Throughout this section, let $\tau=t-s$, $l=\sqrt\tau$,
$D=d_s(x,y)/l$ and $m=(s+t)/2$. By Theorem~\ref{distthm} and
Lemma~\ref{volume}, we have
\begin{equation}\label{change}
 \begin{split}
 d_s(x,y)&\le d_m(x,y)+Cl,\qquad d_t(x,y)\le C(d_s(x,y)+l),\\
 C^{-1}e^{-CD}V_s(y,l)&\le V_t(x,l)\le Ce^{CD}V_s(y,l).
 \end{split}
\end{equation}

\begin{proof}[Proof of the upper bound in \eqref{gaussian}]
First, we show that
\begin{equation}\label{sym}
 \HH\le\frac{C}{V_t(x,l)^{1/2}V_s(y,l)^{1/2}}
       \exp\left\{-c\frac{d_m^2(x,y)}{t-s}\right\}.
\end{equation}
Denote $h_1(z)=H(x,t;z,m)$ and $h_2(z)=H(z,m;y,s)$.
For any nonnegative $f\in C^\infty_0(M)$, applying
Corollary~\ref{pharnack} to $P_{m,t}$ with $p=3/2$, we have
\[
 \left(\int_M h_1 f\dm_m\right)^{3/2}
 \le C P_{m,t}(f^{3/2})(w),\qquad \forall\,w\in B_t(x,l).
\]
Integrating over $B_t(x,l)$ and using \eqref{lone}, we get
\[
 V_t(x,l)\left(\int_M h_1 f\dm_m\right)^{3/2}
       \le C\int_M f^{3/2}\dm_m.
\]
In order to estimate $h_2$, we notice that
\[
 \int_M h_2 f\dm_m=P^*_{s,m}f(y)\le eQ_{s,m}f(y).
\]
Applying \eqref{power} to $Q_{s,m}$ and integrating with respect
to $d\mu_s$ over $B_s(y,l)$, we obtain
\[
 V_s(y,l)\left(\int_M h_2 f\dm_m\right)^{3/2}
       \le C\int_M f^{3/2}\dm_m.
\]
Hence, by duality, we have
\begin{equation}\label{lthree}
 \int_M h_1^3\dm_m\le\frac{C}{V_t(x,l)^2},\qquad
 \int_M h_2^3\dm_m\le\frac{C}{V_s(y,l)^2}.
\end{equation}

Let $X=d_m(x,z)/l$ and $Y=d_m(y,z)/l$. By \eqref{expmom} and
\eqref{dual}, there exists a constant $c>0$ depending only on $n$
such that
\[
 \int_M e^{4cX^2}h_1\dm_m+\int_M e^{4cY^2}h_2\dm_m\le C.
\]
Combining this with \eqref{lthree} and using the Cauchy--Schwarz
inequality, we have
\begin{align}
 \int_M e^{2cX^2}h_1^2\dm_m
 &\le\left(\int_M h_1^3\dm_m\right)^{1/2}
       \left(\int_M e^{4cX^2}h_1\dm_m\right)^{1/2}
 \le\frac{C}{V_t(x,l)},\label{weighted1}\\
 \int_M e^{2cY^2}h_2^2\dm_m
 &\le\frac{C}{V_s(y,l)}.\label{weighted2}
\end{align}
Notice that $d_m^2(x,y)\le2l^2(X^2+Y^2)$. By the reproducing
property of the heat kernel, we get
\[
 \begin{split}
 \HH&=\int_M h_1 h_2\dm_m\\
 &\le\exp\left\{-\frac{c\,d_m^2(x,y)}{2l^2}\right\}
 \left(\int_M e^{2cX^2}h_1^2\dm_m\right)^{1/2}
 \left(\int_M e^{2cY^2}h_2^2\dm_m\right)^{1/2},
 \end{split}
\]
which, together with \eqref{weighted1} and \eqref{weighted2},
proves \eqref{sym}. Notice that $d_m(x,y)/l\ge(D-C)_+$ by
\eqref{change}. Substituting the volume comparison in \eqref{change}
into \eqref{sym} and using $e^{CD-c(D-C)_+^2}\le C'e^{-c'D^2}$,
we obtain
\begin{equation}\label{onevolume}
 \HH\le\frac{C}{V_s(y,l)}e^{-cD^2},\qquad
 \HH\le\frac{C}{V_t(x,l)}e^{-cD^2}.
\end{equation}
\end{proof}

\begin{proof}[Proof of the lower bound in \eqref{gaussian}]
Fix $y\in M$ and let $u(z,q)=H(z,q;y,s)$. By \eqref{onevolume}
and \eqref{doubling}, we can choose $A=C_1/V_s(y,l)$ such that
$u(\cdot,m)\le A/2$. Since $u(\cdot,q)=P_{m,q}u(\cdot,m)$
for $q>m$, the same bound holds on $M\times[m,t]$.
On the other hand, it follows from \eqref{mass}, \eqref{dual}
and \eqref{expmom} that
\[
 \int_M u(z,t)\dm_t(z)\ge e^{-1},\qquad
 \int_{M\setminus B_t(y,Ll)}u(z,t)\dm_t(z)\le Ce^{-cL^2}.
\]
Choosing $L=L(n)$ sufficiently large, we get
$\int_{B_t(y,Ll)}u(z,t)\dm_t(z)\ge1/(2e)$.
Since $V_t(y,Ll)\le CV_s(y,l)$ by Lemma~\ref{volume}, there exists
a point $z_0\in B_t(y,Ll)$ such that
\begin{equation}\label{point}
 u(z_0,t)\ge c/V_s(y,l).
\end{equation}

Applying \eqref{ham} to $u(\cdot,t)=P_{m,t}u(\cdot,m)$, we obtain
\[
 \left|\nabla_t\sqrt{\ln\frac A{u(\cdot,t)}}\right|
       \le\frac C{\sqrt{\tau}}.
\]
Let $\gamma$ be a minimal geodesic joining $z_0$ and $x$ with respect
to $g(t)$. Integrating the above inequality along $\gamma$ and using
\eqref{point} and \eqref{change}, we have
\[
 \sqrt{\ln\frac A{u(x,t)}}\le
 \sqrt{\ln\frac A{u(z_0,t)}}+\frac{C d_t(x,z_0)}{\sqrt\tau}
 \le C(1+D).
\]
This gives the lower bound in \eqref{gaussian}. Substituting this
estimate into \eqref{ham}, we also get
\begin{equation}\label{xgrad}
 |\nabla_x\ln\HH|\le C(1+D)/\sqrt\tau .
\end{equation}
\end{proof}

Next, we estimate $|\nabla_y\ln H|$. In order to avoid the term
involving $\nabla R$ in the Bochner formula for solutions of
\eqref{conjeqn}, we use Duhamel's principle and the gradient estimate
for solutions of \eqref{backeq}.

\Needspace{9\baselineskip}
\begin{lemma}\label{conjlemma}
Let $u(\cdot,q)=P^*_{q,b}f$, $s\le q\le b$, where $f$ is a bounded
nonnegative measurable function and $0\le s<b\le1$. If $0\le u\le A$ on
$M\times[s,b]$, then for any $y\in M$ with $u(y,s)>0$, we have
\begin{equation}\label{conjgrad}
 |\nabla_s\ln u(y,s)|\le\frac C{\sqrt{b-s}}
                    \sqrt{1+\ln\frac A{u(y,s)}} .
\end{equation}
\end{lemma}

\begin{proof}
Denote $w_q=e^{R_0(b-q)}u(\cdot,q)$ and $a_q=R_0-R(\cdot,q)$.
Then $0\le a_q\le2$ and $(\partial_q+\Delta_q)w_q=-a_qw_q$.
By Duhamel's principle, we have
\begin{equation}\label{duh}
 w_s=Q_{s,b}f+\int_s^b Q_{s,q}(a_q w_q)\dd q .
\end{equation}
For completeness, we justify \eqref{duh} in the noncompact case.
Let $\{\Omega_j\}$ be a smooth exhaustion of $M$ and let $P^{*,j}$
and $Q^j$ denote the corresponding Dirichlet operators. Setting
$w_q^j=e^{R_0(b-q)}P^{*,j}_{q,b}f$, for $s<d\le b$ we have
\[
 w_s^j=Q^j_{s,d}w_d^j+\int_s^d Q^j_{s,q}(a_q w_q^j)\dd q .
\]
Extending the Dirichlet kernels and $w_q^j$ by zero outside
$\Omega_j$, we see that they are nondecreasing in $j$. Since
$a_q\ge0$, letting $j\to\infty$ and applying the monotone
convergence theorem, we obtain \eqref{duh} for $d=b$ and
$Q_{s,d}w_d\le w_s$ for any $s<d\le b$.

Fix $y\in M$ with $u(y,s)>0$. Denote $w_*=w_s(y)$ and $A_1=2e A$.
For any $0\le g\le A_1$, by \eqref{ham},
\begin{equation}\label{qform}
 |\nabla_s Q_{s,q}g(y)|\le\frac C{\sqrt{q-s}}\,
             m_g\sqrt{\ln\frac {A_1}{m_g}},\qquad m_g=Q_{s,q}g(y),
\end{equation}
where the right-hand side is taken to be zero when $m_g=0$.
For $g=f$ at $q=b$ and $g=a_q w_q$ at $s<q<b$, we have
$0\le g\le A_1$ and $m_g\le2w_*$. Thus
\[
 m_g\sqrt{\ln(A_1/m_g)}\le
 Cw_*\sqrt{1+\ln(A_1/w_*)}.
\]
This is clear if $m_g=0$ or $w_*\le m_g\le2w_*$. For $0<m_g<w_*$,
it follows by taking $z=m_g/w_*$ and noticing that
$\sup_{0<z\le1}z\sqrt{\ln(1/z)}<\infty$.

We next justify the differentiation of \eqref{duh} with respect
to $y$. For $0<\delta<b-s$, we first integrate
over $[s+\delta,b]$.
Since $m_g\sqrt{\ln(A_1/m_g)}\le CA_1$, by \eqref{qform} the
gradient of the integrand is bounded by $CA_1/\sqrt{q-s}$ on $M$.
In particular, the integral of this bound over $(s,s+\delta)$
is at most $CA_1\sqrt\delta$. Thus the truncated integrals
converge in $C^1$ on each compact subset of $M$ as $\delta\to0$.
Differentiating \eqref{duh} and using the preceding estimate in
terms of $w_*$, we obtain
\[
 |\nabla_s w_s(y)|\le C\left(\frac1{\sqrt{b-s}}+2\sqrt{b-s}\right)
          w_*\sqrt{1+\ln(A_1/w_*)}.
\]
Dividing both sides by $w_*$ and using $b-s\le1$ gives
\eqref{conjgrad}.
\end{proof}

\begin{proof}[Proof of \eqref{loggrad}--\eqref{mixed}]
We now fix $(x,t)$ and let $u(z,q)=H(x,t;z,q)$ for $s\le q\le m$.
Since $t-q\ge\tau/2$, by the second inequality in \eqref{onevolume}
and \eqref{doubling} we have
\[
 u(z,q)\le\frac C{V_t(x,\sqrt{t-q})}
          \le\frac{C_2}{V_t(x,l)}:=A.
\]
Also, by the lower bound in \eqref{gaussian} and \eqref{change},
\[
 \ln\frac A{u(y,s)}\le C+CD^2+\ln\frac{V_s(y,l)}{V_t(x,l)}
                \le C(1+D^2).
\]
Applying Lemma~\ref{conjlemma} with $b=m$ and $f=u(\cdot,m)$,
we obtain the desired estimate of $|\nabla_y\ln H|$. Combining this
with \eqref{xgrad}, we get \eqref{loggrad}.
Multiplying both sides of \eqref{loggrad} by $H$ and using the upper
bound in \eqref{gaussian} gives \eqref{grad}.

To prove \eqref{mixed}, let $h_1,h_2,X$ and $Y$ be as in the proof
of \eqref{sym}. By \eqref{dist} and \eqref{loggrad}, we have
\[
 |\nabla_x h_1|\le C(1+X)h_1/l,\qquad
 |\nabla_y h_2|\le C(1+Y)h_2/l .
\]
Hence, by \eqref{weighted1} and \eqref{weighted2},
\[
 \int_M e^{cX^2}|\nabla_x h_1|^2\dm_m\le\frac{C}{l^2V_t(x,l)},
 \qquad
 \int_M e^{cY^2}|\nabla_y h_2|^2\dm_m\le\frac{C}{l^2V_s(y,l)} .
\]
To differentiate the reproducing formula, fix $s<t$ and let
$x,y$ vary in a compact set $K\subset M$. Then the volumes in
the denominators have a positive lower bound independent of $x$
and $y$. Fix $o\in M$ and take $A>2\max_{z\in K}d_m(o,z)$. Outside $B_m(o,A)$ we have $X,Y\ge A/(2l)$. The weighted
estimates and the Cauchy--Schwarz inequality therefore bound the
integrals of $h_1h_2$ and of the absolute values of its first and
mixed derivatives on this complement by $C_{s,t,K}e^{-cA^2/l^2}$. Differentiating the integral over
$B_m(o,A)$ and then letting $A\to\infty$, we get
\[
 \nabla_x\nabla_y\HH=\int_M\nabla_x h_1\otimes\nabla_y h_2\dm_m.
\]
Applying the same argument as in the proof of \eqref{sym}, we
obtain \eqref{mixed}.
\end{proof}

\Needspace{17\baselineskip}
\section{Time derivative of the heat kernel and mean value inequalities}\label{seclocal}

In this section, we first construct a cut-off function and use it to
estimate the Laplacian of a solution of \eqref{heateqn}. We then apply this estimate to the heat kernel to complete the
proof of Theorem~\ref{heatthm}. As an application, we derive
mean value inequalities for solutions of the heat equation and
its conjugate equation.

\begin{lemma}\label{localcut}
Fix $0<\alpha<\beta<1$. There exist positive constants $\kappa<1/4$
and $C$ depending only on $n,\alpha$ and $\beta$ such that for any
$p\in M$, $0<T\le1$ and $0<r\le\sqrt{2T}$, there is a smooth function
$\phi$ on $M\times([T-\kappa r^2,T+\kappa r^2]\cap[0,1])$ satisfying
$0\le\phi\le1$,
\[
 \phi(\cdot,q)=1\ \text{on }B_T(p,\alpha r),\qquad
 \supp\phi(\cdot,q)\Subset B_T(p,\beta r)
\]
and
\begin{equation}\label{cutlocal}
 |\nabla\phi|\le C/r,\qquad
 |\partial_q\phi|+|\Delta_q\phi|\le C/r^2.
\end{equation}
\end{lemma}

\begin{proof}
Choose $\alpha_1$ and $\beta_1$ such that
$\alpha_1-\alpha=\beta_1-\alpha_1=\beta-\beta_1=(\beta-\alpha)/3$.
Let $a=T-2\kappa r^2\ge0$. Since $r\le\sqrt2$, by
\eqref{dist} we have
\[
 B_T(p,\alpha r)\subset B_a(p,\alpha_1r),\qquad
 \overline{B_a(p,\beta_1r)}\subset B_T(p,\beta r)
\]
provided that $\kappa$ is sufficiently small. Indeed, it suffices
to have $\alpha+C\sqrt{2\kappa}<\alpha_1$ and
$e^{2C\sqrt\kappa}\beta_1+C\sqrt{2\kappa}<\beta$. Choose a Lipschitz
function $0\le f\le1$ which is equal to one on $B_a(p,\alpha_1r)$,
vanishes outside $B_a(p,\beta_1r)$ and is linear in $d_a(p,\cdot)$
on the annulus. Denote $u(\cdot,q)=P_{a,q}f$. For
$|q-T|\le\kappa r^2$ and $q\le1$, we have
$\kappa r^2\le q-a\le3\kappa r^2$. Thus by \eqref{forwardlap},
\[
 |u-f|\le C\sqrt\kappa,\qquad
 |\nabla u|\le C/r,\qquad |\partial_q u|=|\Delta_q u|
                              \le C/(\sqrt\kappa\,r^2).
\]
Decreasing $\kappa$ if necessary, we may assume that
$C\sqrt\kappa<1/4$. Taking $\phi=\eta(u)$, where $\eta$ is the
function used in the proof of Lemma~\ref{cutoff}, we obtain
\eqref{cutlocal}. This completes the proof.
\end{proof}

\begin{lemma}\label{locallap}
Let $p\in M$ and $0<T\le1$. There exist constants $0<\kappa<1/4$
and $C>0$ depending only on $n$ such that if $0<r\le\sqrt{2T}$ and
$u$ is a smooth solution of
\eqref{heateqn} in $B_T(p,r)\times[T-\kappa r^2,T]$, then
\begin{equation}\label{localestimate}
 |\Delta_T u(p,T)|\le
 \frac{C}{r^2}\sup_{B_T(p,r)\times[T-\kappa r^2,T]}|u|.
\end{equation}
\end{lemma}

\begin{proof}
By homogeneity, we may assume that $|u|\le1$. In order to
estimate $\Delta u$ from above and below, we consider
\[
 S_\pm=(32+u^2)|\nabla u|^2\pm\Delta u-R.
\]
By \eqref{evol} and \eqref{bernstein}, we have
\[
 \begin{split}
 \heat S_\pm
 &\le -48|\Hess u|^2-|\nabla u|^4
             +2|\Ric||\Hess u|-2|\Ric|^2\\
 &\le -47|\Hess u|^2-|\nabla u|^4-|\Ric|^2\le-cS_\pm^2,
 \end{split}
\]
where we have used
$|\Delta u|^2\le n|\Hess u|^2$ and $R^2\le n|\Ric|^2$ in the
last inequality.

Let $\phi$ be the cut-off function in Lemma~\ref{localcut} with
$\alpha=1/2$ and $\beta=3/4$. Choose a smooth function $0\le\rho\le1$
on $[T-\kappa r^2,T]$ with $\rho(T-\kappa r^2)=0$, $\rho(T)=1$
and $|\rho'|\le C/r^2$. Setting $\psi=\rho\phi^2$, by
\eqref{cutlocal} we have $\heat\psi+2|\nabla\psi|^2/\psi\le C/r^2$
on the set where $\psi>0$. At a positive maximum point of $\psi S_\pm$,
we obtain
\[
 0\le \heat(\psi S_\pm)\le-c\psi S_\pm^2+Cr^{-2}S_\pm.
\]
It follows that $\psi S_\pm\le C/r^2$. Since $\psi(p,T)=1$, we
have $\pm\Delta_T u(p,T)\le C/r^2+R(p,T)$ for both choices of
the sign. In view of $|R|\le1\le2/r^2$, this gives
\eqref{localestimate}.
\end{proof}

\begin{proof}[Proof of \eqref{logtime} and \eqref{time} in Theorem~\ref{heatthm}]
Fix $(y,s)$ and let $u(z,q)=H(z,q;y,s)$. In order to use
Lemma~\ref{locallap}, we need to compare the supremum of $u$ on a
neighborhood of $(x,t)$ with $u(x,t)$. For this purpose, choose
\begin{equation}\label{rad}
 r=\frac{\sqrt{t-s}}{1+D},\qquad D=\frac{d_s(x,y)}{\sqrt{t-s}}.
\end{equation}
Let $t-\kappa r^2\le q\le t$, where $\kappa$ is the constant in
Lemma~\ref{locallap}. Since $q-s\ge(t-s)/2$, for any $z\in B_q(x,Lr)$,
by \eqref{dist} we have
\[
 d_s(z,y)\le d_s(x,y)+d_s(x,z)
           \le d_s(x,y)+Lr+C\sqrt{t-s}.
\]
Substituting the above estimate into \eqref{xgrad}, we get
$|\nabla_q\ln u(z,q)|\le C(n,L)/r$. Integrating along a minimal
geodesic from $x$ to $z$ with respect to $g(q)$, we get
\begin{equation}\label{localcomp}
 C(n,L)^{-1}u(x,q)\le u(z,q)\le C(n,L)u(x,q),
                     \qquad \forall\,z\in B_q(x,Lr).
\end{equation}
On the other hand, for $q<t$, it follows from \eqref{expmom} that
\[
 P_{q,t}\big(\mathbf{1}_{M\setminus B_q(x,Lr)}\big)(x)
       \le C\exp\left\{-\frac{cL^2r^2}{t-q}\right\}.
\]
Since $t-q\le\kappa r^2$ and $d_q\le d_t+C\sqrt{t-q}$, we may choose
$L=L(n)$ such that for all the above $q<t$,
\[
 \int_{B_q(x,Lr)} H(x,t;z,q)\dm_q(z)\ge\frac12,\qquad
 B_t(x,r)\subset B_q(x,Lr).
\]
Hence, by \eqref{localcomp},
\[
 u(x,t)=\int_M H(x,t;z,q)u(z,q)\dm_q(z)\ge c u(x,q).
\]
Using \eqref{localcomp} again, we conclude that
\[
 \sup_{B_t(x,r)\times[t-\kappa r^2,t]}u\le C u(x,t).
\]
Applying Lemma~\ref{locallap} and recalling \eqref{rad}, we obtain
\[
 \frac{|\partial_t u(x,t)|}{u(x,t)}
 =\frac{|\Delta_t u(x,t)|}{u(x,t)}
 \le\frac{C}{r^2}\le\frac{C(1+D^2)}{t-s}.
\]
This proves \eqref{logtime}. Combining \eqref{logtime} with
\eqref{gaussian} gives \eqref{time}. Finally, by \eqref{dist}
and \eqref{comparevol}, we can replace $d_s$ and $V_s$ by $d_t$
and $V_t$, respectively. This completes the proof of
Theorem~\ref{heatthm}.
\end{proof}

We conclude this section with two mean value inequalities.
The first one uses the gradient estimate in the earlier space
variable and the second one uses that in the later space variable.

\Needspace{20\baselineskip}
\begin{proposition}\label{mean}
Let $p\in M$, $0<T\le1$, $0<r\le\sqrt T$ and $\tau=\kappa r^2$,
where $\kappa>0$ is a
sufficiently small constant depending only on $n$. Denote
\[
 \begin{array}{ll}
 Q^-=B_T(p,r)\times[T-\tau,T],&
 Q^-_1=B_T(p,r/8)\times[T-\tau/4,T],\\
 Q^+=B_T(p,r)\times[T,T+\tau],&
 Q^+_1=B_T(p,r/8)\times[T,T+\tau/4].
 \end{array}
\]
If $u$ is a smooth solution of \eqref{heateqn} on $Q^-$, then
\begin{equation}\label{meanf}
 \sup_{Q^-_1}|u|\le\frac{C}{r^2 V_T(p,r)}
                     \iint_{Q^-}|u|\dm_q\dd q.
\end{equation}
If $T+\tau\le1$ and $v$ is a smooth solution of \eqref{conjeqn}
on $Q^+$, then
\begin{equation}\label{meanb}
 \sup_{Q^+_1}|v|\le\frac{C}{r^2 V_T(p,r)}
                     \iint_{Q^+}|v|\dm_q\dd q .
\end{equation}
\end{proposition}

\begin{proof}
Let $\phi$ be as in Lemma~\ref{localcut} with $\alpha=1/4$ and
$\beta=1/2$. Take a smooth function $0\le\rho\le1$ such that $\rho=1$
for $|q-T|\le\tau/2$, $\rho=0$ for $|q-T|\ge3\tau/4$ and
$|\rho'|\le C/\tau$. Set $\psi=\rho\phi$. For $(x,t)\in Q^-_1$,
denote $H_-(z,q)=H(x,t;z,q)$ for $q<t$. Since
$\heat(\psi u)=u\heat\psi-2\ip{\nabla\psi}{\nabla u}$, applying
Duhamel's principle to $\psi u$ and integrating by parts, we get
\[
 u(x,t)=\int_{T-\tau}^t\!\!\int_M u(z,q)
 \big[H_-(\partial_q\psi+\Delta_q\psi)
        +2\ip{\nabla_z H_-}{\nabla\psi}\big]\dm_q(z)\dd q.
\]
Similarly, for $(x,t)\in Q^+_1$, denote $H_+(z,q)=H(z,q;x,t)$ for
$q>t$. Using the conjugate heat equation and integrating from $t$
to $T+\tau$, we obtain
\[
 v(x,t)=\int_t^{T+\tau}\!\!\int_M v(z,q)
 \big[H_+(-\partial_q\psi+\Delta_q\psi)
        +2\ip{\nabla_z H_+}{\nabla\psi}\big]\dm_q(z)\dd q.
\]
Notice that, in differentiating $\int_M H_+\psi v\dm_q$, the
term involving $Rv$ cancels the term arising from
$\partial_qd\mu_q=-R\,d\mu_q$. Here $\nabla_z H_-$ and
$\nabla_z H_+$ are taken with respect to the earlier and the
later space variables, respectively. To justify the two formulas,
we first integrate up to $t-\delta$ in the first case and from
$t+\delta$ in the second case. As $\delta\to0$, the boundary
terms tend to $u(x,t)$ and $v(x,t)$ by the defining property of
the heat kernel. The following estimates justify passage to the
limit in the integrals.

Let $h=|q-t|>0$. For any $w\in B_T(p,r)$ and $b\in[0,1]$ with $|b-T|\le\tau$,
by \eqref{dist} we have $B_T(p,r)\subset B_b(w,Cr)$. By \eqref{density} and \eqref{doubling}, comparing the volumes
first at radii $Cr$ and $r$ and then successively halving the
radius until it is at most $\sqrt h$, we get
\[
 V_b(w,\sqrt h)\ge c\left(\frac{\sqrt h}{r}\right)^N V_T(p,r),
                      \qquad 0<h\le\tau,
\]
where $N$ depends only on $n$. On the support of $\rho'$, we have
$h\ge\tau/4$ and hence $r^2/h\le4/\kappa$, so that $1\le C(\kappa)e^{-cr^2/h}$. On the support
of the derivatives of $\phi$, $d_T(x,z)\ge r/8$. Since $|\min\{q,t\}-T|\le\kappa r^2$, by \eqref{dist} we have
$d_{\min\{q,t\}}(x,z)\ge cr$ provided that $\kappa$ is sufficiently
small.
Thus by \eqref{gaussian},
\eqref{grad} and \eqref{cutlocal}, in either case the absolute value
of the expression in brackets is bounded by
\[
 \frac{C}{r^2 V_T(p,r)}
 \left(\frac{r}{\sqrt h}\right)^{N+1}e^{-cr^2/h}
 \le \frac{C}{r^2 V_T(p,r)}.
\]
This gives \eqref{meanf} and \eqref{meanb}.
\end{proof}

\section{Backward pseudolocality}\label{secback}

In order to prove Theorem~\ref{backthm}, we need the following
local derivative estimates of Bamler and Zhang
\cite[Lemma 6.1]{BZ1}. We give a proof in the complete case by
using the cut-off function constructed in Lemma~\ref{localcut}
and the maximum principle.

\begin{lemma}\label{derivatives}
Let $p\in M$ and $0<a\le\sqrt T$. Suppose that
\[
 |\Rm|\le a^{-2}\quad\text{on }B_T(p,a)\times[T-a^2,T].
\]
Then at $(p,T)$, for any integer $j\ge0$,
\begin{align}
 |\nabla^j\Rm|&\le C_j a^{-2-j},\qquad
 |\nabla^j\Ric|\le C_j\sqrt{R_0}\,a^{-1-j},\label{deriv}\\
 |\partial_t\Rm|&\le C_*\sqrt{R_0}\,a^{-3},\label{dertime}
\end{align}
where $C_j$ depends only on $n$ and $j$, and $C_*$ depends only on
$n$. Here $\Rm$ is regarded as a $(0,4)$-tensor. The estimate \eqref{dertime} also holds for
$\big|\partial_t|\Rm|\big|$ at points where $|\Rm|\ne0$, after
increasing $C_*$ if necessary.
\end{lemma}

\begin{proof}
Consider the rescaled Ricci flow $\widetilde g(q)=a^{-2}g(T+a^2 q)$,
$-1\le q\le0$. For simplicity, we omit the tilde. Then
\[
 |\Rm|\le1,\qquad |R|\le A:=a^2R_0
       \quad\text{on } B_0(p,1)\times[-1,0].
\]
Before rescaling, we apply Lemma~\ref{localcut} with $r=a$,
$\alpha=1/2$ and $\beta=3/4$. Multiplying the square of this
cut-off function by a suitable function of time and rescaling,
we obtain a smooth function $0\le\psi\le1$ which is equal
to one in a neighborhood of
$(p,0)$ and vanishes near the parabolic boundary of the above cylinder.
Moreover,
\begin{equation}\label{cutpsi}
 |\heat\psi|+\frac{|\nabla\psi|^2}{\psi}\le C
\end{equation}
wherever $\psi>0$. For all $q\in[-1,0]$, the support of
$\psi(\cdot,q)$ is contained in a fixed compact subset of $B_0(p,1)$.

Denote $X_j=|\nabla^j\Rm|^2$. By the evolution equation of the
curvature tensor and the commutation formulas under the Ricci flow
(see, e.g., \cite{Shi}), we have
\begin{equation}\label{evolx}
 \heat X_j\le-2X_{j+1}
       +C_j\sqrt{X_j}\sum_{i=0}^j\sqrt{X_i X_{j-i}} .
\end{equation}
We first show by induction that $\psi^jX_j\le C_j$. Since $X_0\le1$,
we have $\heat X_0\le-2X_1+C$. Suppose that $\psi^i X_i\le C_i$
holds for $0\le i<j$. For $1\le i\le j-1$, we have
$\sqrt{X_i X_{j-i}}\le C_j\psi^{-j/2}$. Also, by \eqref{cutpsi},
\[
 2|\ip{\nabla\psi^j}{\nabla X_j}|
 \le4j\psi^{j-1}|\nabla\psi|\sqrt{X_j X_{j+1}}
 \le\psi^j X_{j+1}+C_j\psi^{j-1}X_j.
\]
Multiplying \eqref{evolx} by $\psi^j$, we see that the terms
corresponding to $i=0$ and $i=j$ are bounded above by
$C_j\psi^j X_j$. For $1\le i\le j-1$, we use $2\psi^{j/2}\sqrt{X_j}\le1+\psi^jX_j$. It follows that
\[
 \heat(\psi^jX_j)\le-\psi^j X_{j+1}+C_j\psi^{j-1}X_j+C_j.
\]
Let $b_j=1$. Choosing $b_{j-1},\ldots,b_0$ in this order, each
sufficiently large, we obtain
\[
 \heat\left(\sum_{i=0}^j b_i\psi^iX_i\right)\le C_j.
\]
In fact, for each $i=j,\ldots,1$, we choose $b_{i-1}$ so that
the coefficient of $\psi^{i-1}X_i$ is nonpositive. Outside the support of $\psi$, including
the parabolic boundary, the sum is bounded by $b_0$. Subtracting $C_j(q+1)$ from the above sum and applying the
maximum principle, we obtain $\psi^jX_j\le C_j$.

Next, let $Y_j=|\nabla^j\Ric|^2$. Similarly, we have
\[
 \heat Y_j\le-2Y_{j+1}
          +C_j\sqrt{Y_j}\sum_{i=0}^j\sqrt{X_iY_{j-i}} .
\]
Since $\psi^{i/2}\sqrt{X_i}\le C_i$, by the Cauchy--Schwarz
inequality,
\[
 \psi^{j+1}\sqrt{Y_j X_i Y_{j-i}}
 \le C_j\big(\psi^jY_j+\psi^{j-i}Y_{j-i}\big).
\]
Using \eqref{cutpsi} again, we obtain
\begin{equation}\label{rica}
 \heat(\psi^{j+1}Y_j)\le-\psi^{j+1}Y_{j+1}
                       +C_j\sum_{i=0}^j\psi^iY_i .
\end{equation}
Fix $m\ge0$. Setting $c_m=1$ and choosing $c_{m-1},\ldots,c_0$
successively, we absorb all the terms $\psi^iY_i$ with $i\ge1$ in
\eqref{rica}. To absorb the remaining multiple of $Y_0$, we use
$\heat R=2Y_0$. Thus for some $L=L(n,m)$,
\[
 \heat\left(\sum_{j=0}^m c_j\psi^{j+1}Y_j-LR\right)\le0.
\]
On the zero set of $\psi$ the expression in parentheses is bounded
above by $LA$. The maximum principle gives
\[
 \sum_{j=0}^m c_j\psi^{j+1}Y_j-LR\le LA,
\]
which implies $Y_m(p,0)\le2LA$. Returning to the original metric, we obtain \eqref{deriv}. Finally, by the variation formula of the curvature
tensor under \eqref{rf}, we have
\[
 |\partial_t\Rm|\le C\big(|\nabla^2\Ric|+|\Rm||\Ric|\big).
\]
Differentiating the norm gives an additional term bounded by
$C|\Ric||\Rm|$. Thus \eqref{dertime} follows from \eqref{deriv}.
\end{proof}

\begin{proof}[Proof of Theorem~\ref{backthm}]
Notice that the curvature bound in Theorem~\ref{backthm} is
assumed only at time $T$, while Lemma~\ref{derivatives} requires
a bound on a parabolic neighborhood. We first show that for
some constants $C$ and $c_0>0$ depending only on $n$,
\begin{equation}\label{rough}
 |\Rm|\le Cr^{-2}\quad\text{on }
 B_T(p,3r/4)\times[T-c_0r^2,T].
\end{equation}

Let $\phi$ be the cut-off function in Lemma~\ref{localcut} with
$\alpha=3/4$ and $\beta=7/8$. Denote by $C_\phi$ and $\kappa$
the corresponding constants. Choose $B>8\sqrt2\,C_*+2$, where
$C_*$ is the constant in \eqref{dertime}. We then choose $\lambda>0$ so small that
\begin{equation}\label{choices}
 \lambda<\min\{1/2,B\kappa\},\qquad
 \lambda C_\phi\le1/4,\qquad
 \lambda(B+\lambda C_\phi)\le1/2.
\end{equation}
For $(z,q)\in M\times[T-\kappa r^2,T]$, set
\[
 W(z,q)=\left(\lambda r\phi(z,q)-\frac{B(T-q)}r\right)_+,\qquad
 F(z,q)=\min\{r,|\Rm|^{-1/2}(z,q)\},
\]
where $F=r$ when $|\Rm|=0$. We claim that $W\le F$.

Suppose to the contrary that $W-F$ is positive somewhere.
Since the support of $W(\cdot,q)$ is contained in a fixed compact
subset of $B_T(p,r)$ for each $q$, $W-F$ attains its positive
maximum at some point $(x,t)$.
Notice that $W(\cdot,T-\kappa r^2)=0$ and $W(\cdot,T)\le F(\cdot,T)$
by the assumption on the curvature at time $T$. Thus
$T-\kappa r^2<t<T$ and
\begin{equation}\label{value}
 0<f:=F(x,t)< W(x,t)\le\lambda r .
\end{equation}
In particular, $|\Rm|(x,t)>0$ and both $F$ and $W$ are smooth near
$(x,t)$. Put $L=B+\lambda C_\phi$. By \eqref{cutlocal}, $W$ is
Lipschitz continuous in time with Lipschitz constant $L/r$. Hence
by \eqref{choices} and \eqref{value},
\[
 t-(T-\kappa r^2)\ge\frac{rW(x,t)}{L}>
             \frac{rf}{L}\ge 2f^2.
\]
For any $z\in B_t(x,f/2)$ and $t-f^2/4\le q\le t$, by the
maximality of $W-F$ we have
\begin{align*}
 F(z,q)&\ge f+W(z,q)-W(x,t)\\
 &\ge f-\frac Lr(t-q)-\lambda C_\phi d_t(z,x)\\
 &\ge f-\frac{Lf^2}{4r}-\frac{\lambda C_\phi f}{2}
 \ge\frac f2.
\end{align*}
In the second inequality, we have used the Lipschitz continuity
of $W(z,\cdot)$ in time and the gradient estimate of $\phi(\cdot,t)$
with respect to $g(t)$.
Consequently,
\[
 |\Rm|\le(f/2)^{-2}\quad\text{on }
 B_t(x,f/2)\times[t-f^2/4,t].
\]
Since $\partial_t(W-F)(x,t)=0$ and $F=|\Rm|^{-1/2}$ near
$(x,t)$, applying Lemma~\ref{derivatives} with $a=f/2$, we get
\[
 \frac{B-\lambda C_\phi}{r}\le\partial_t W(x,t)
 =\partial_t F(x,t)\le\tfrac12 f^3 C_*\sqrt{R_0}(f/2)^{-3}
 =4C_*\sqrt{R_0}.
\]
Since $r\sqrt{R_0}\le\sqrt2$, this contradicts the choice of $B$.
This proves the claim. Choosing $c_0=\lambda/(2B)$, we have
$F\ge W\ge\lambda r/2$ on the cylinder in \eqref{rough}.
Thus \eqref{rough} holds with $C=4/\lambda^2$.

It remains to improve the constant in \eqref{rough} on a smaller
parabolic neighborhood. We first choose $\theta>0$ and then
$\delta>0$ so small that
\[
 \theta\le\lambda/2,\qquad \theta^2+\delta\le c_0,\qquad
 e^{C\sqrt{2\delta}}\theta+C\sqrt\delta<1/4,\qquad
 C_*\sqrt2\,\theta^{-3}\delta\le1,
\]
where $C$ is the constant in \eqref{dist}. For any $y\in B_T(p,r/2)$
and $T-\delta r^2\le t\le T$, by \eqref{dist} we have
$B_t(y,\theta r)\subset B_T(p,3r/4)$. Hence \eqref{rough} implies
\[
 |\Rm|\le(\theta r)^{-2}\quad\text{on }
 B_t(y,\theta r)\times[t-(\theta r)^2,t].
\]
Applying \eqref{dertime} at $(y,t)$ and integrating with respect to
time, we obtain
\[
 |\Rm|(y,t)\le|\Rm|(y,T)+
          C_*\sqrt{R_0}(\theta r)^{-3}(T-t)\le 2r^{-2}.
\]
Here we have used the fact that $|\Rm|(y,\cdot)$ is locally
Lipschitz and its derivative vanishes almost everywhere on its
zero set.
This completes the proof of Theorem~\ref{backthm}.
\end{proof}

\Needspace{13\baselineskip}
\begin{corollary}\label{radii}
For $p\in M$ and $0<T\le1$, denote
\begin{align*}
 r_1&=\sup\{0<r\le\sqrt T:\ |\Rm|(\cdot,T)\le r^{-2}
                                      \text{ on }B_T(p,r)\},\\
 r_2&=\sup\{0<r\le\sqrt T:\ |\Rm|\le r^{-2}
                          \text{ on }B_T(p,r)\times[T-r^2,T]\}.
\end{align*}
Then $cr_1\le r_2\le r_1$. Moreover, at $(p,T)$,
\begin{equation}\label{radiusRic}
 |\nabla^j\Ric|\le C_j\sqrt{R_0}\,r_1^{-1-j},\qquad
 |\partial_t\Rm|\le C\sqrt{R_0}\,r_1^{-3}.
\end{equation}
\end{corollary}

\begin{proof}
For any $0<r<r_1$, applying Theorem~\ref{backthm} and taking
$c=\min\{1/2,\sqrt\delta\}$, we get $r_2\ge cr$. Since $r_2\le r_1$,
letting $r\to r_1$ gives the first assertion. The estimates in
\eqref{radiusRic} follow by applying Lemma~\ref{derivatives} with $a=cr$ and again
letting $r$ tend to $r_1$.
\end{proof}

\Needspace{19\baselineskip}
\section{An \texorpdfstring{$\eps$}{epsilon}-regularity theorem in dimension four}\label{secenergy}

We first recall a consequence of the work of Cheeger and Tian
\cite{CT} and Li \cite{Li,Li2}. In the proof of
Theorem~\ref{energythm}, we shall need both an upper and a lower
bound for the radius of the ball in \eqref{normenergy}.

\begin{lemma}\label{selection}
For any $\eta>0$, there exist positive constants $\eps_0$ and
$\vartheta$ depending only on $\eta$ such that the following holds.
Let $(M^4,g)$ be a complete Riemannian manifold. Suppose that for
some $x\in M$ and $b>0$,
\[
 \sup_{B(x,b)}|\Ric|\le3b^{-2},\qquad
 \int_{B(x,b)}|\Rm|^2\dm\le\eps_0.
\]
Then there exists $s\in[\vartheta b,b]$ such that
\begin{equation}\label{normenergy}
 \frac{s^4}{\Vol(B(x,s))}\int_{B(x,s)}|\Rm|^2\dm\le\eta.
\end{equation}
\end{lemma}

\begin{proof}
By scaling, we may assume that $b=1$. Ge and Jiang \cite[Theorem 3.4]{GJ} give a lower bound for $s$
in (3.18). See also Section~1 of \cite{Li2} for the choice of a
smaller concentric ball. For completeness, we explain why one can
also require $s\le1$ in the present situation.

Let $V=\Vol(B(x,1))$. We shall construct a closed four-manifold
$(\widetilde M,\widetilde g)$ of volume at most $6V$ such that
the metric is unchanged on a neighborhood of $\overline{B(x,1)}$
and $B_{\widetilde g}(x,s)=B_g(x,s)$ for $0<s\le1$.

In fact, the boundary of $B(x,1)$ has zero volume, since it is
contained in the image of the unit sphere in $T_xM$ under the
exponential map. If $\overline{B(x,1)}=M$, then $M$ is compact and we take
$(\widetilde M,\widetilde g)=(M,g)$. Otherwise, we choose a
relatively compact domain with smooth boundary containing
$\overline{B(x,1)}$ and having volume at most $2V$.
In a sufficiently thin collar of its boundary, disjoint from
$\overline{B(x,1)}$, we deform the metric to a product metric near the boundary so
that the volume of the domain is at most $3V$. Doubling this
domain along its boundary gives the desired closed manifold. Indeed,
a curve from $x$ must have length at least one before leaving the
original unit ball, and each point inside it can be joined to $x$ by
a minimal geodesic in this ball. Thus all the distances from $x$ to points in $B(x,1)$ are
preserved.

We now apply \cite[Theorem 3.4]{GJ} to $(\widetilde M,\widetilde g)$
with $r=1$ and $\eta/6$ in place of $\eps$. Choose $\eps_0$ smaller
than the corresponding threshold $\delta(\eta/6)$ and put
$\vartheta=\min\{1,a(\eta/6)\}$, in the notation of \cite{GJ}.
Since both assumptions on the unit ball are preserved, there
exists $s\ge\vartheta$ such that \eqref{normenergy} holds for
$\widetilde g$ with $\eta$ replaced by $\eta/6$. If $s\le1$,
the conclusion follows immediately. If $s>1$, by the volume
bound for $\widetilde M$, we have
\[
 \frac1V\int_{B(x,1)}|\Rm|^2\dm
 \le\frac6{\Vol_{\widetilde g}(B_{\widetilde g}(x,s))}
   \int_{B_{\widetilde g}(x,s)}
     |\widetilde{\Rm}|^2\dd\widetilde\mu\le\frac{\eta}{s^4}\le\eta .
\]
Hence in this case we may take $s=1$.
\end{proof}

\begin{proof}[Proof of Theorem~\ref{energythm}]
Let $x$ be a maximum point of the function
\[
 (r-d_T(p,z))^2|\Rm|(z,T)
\]
on $\overline{B_T(p,r)}$. Denote $d=r-d_T(p,x)$,
$Q=|\Rm|(x,T)$ and $M_0=d^2Q$. To prove the first assertion, it suffices to show that $M_0$
is bounded by a universal constant. We may assume that $M_0\ge16$. By the
choice of $x$, we have
\begin{equation}\label{maxpoint}
 |\Rm|(z,T)\le4Q,\qquad \forall\,z\in B_T(x,d/2).
\end{equation}

Let $a=1/(2\sqrt Q)$. Since $a\le d/8$ and $d^2\le2T$, we can
apply Theorem~\ref{backthm} at each $z\in B_T(x,d/4)$ with radius
$a$. By \eqref{maxpoint}, we obtain
\[
 |\Rm|\le 2a^{-2}\quad\text{on }
 B_T(z,a/2)\times[T-\delta a^2,T].
\]
Applying Lemma~\ref{derivatives} with radius
$a\min\{1/2,\sqrt\delta\}$, we have
\begin{equation}\label{smallric}
 |\Ric|(z,T)\le C_1\sqrt{R_0Q},\qquad
 |\nabla\Rm|(z,T)\le C_2 Q^{3/2}
 \quad\text{for all }z\in B_T(x,d/4).
\end{equation}
Choose $\beta=\min\{1/2,1/(2C_2)\}$. Since $\beta/\sqrt Q\le d/8$,
we can integrate the second estimate in \eqref{smallric} along a
minimizing $g(T)$-geodesic from $x$ to obtain
\begin{equation}\label{qm}
 |\Rm|(z,T)\ge Q/2,\qquad z\in B_T(x,\ell),\quad
                   \ell=\beta/\sqrt Q.
\end{equation}

Notice that in order to apply Lemma~\ref{selection}, we only need
a Ricci curvature bound on a ball whose radius is a suitable
multiple of $Q^{-1/2}$. In fact, by the Bishop--Gromov volume
comparison theorem, there exists a universal constant $c_1>0$
such that, if $|\Ric|\le3b^{-2}$ on $B_T(x,b)$, then
\begin{equation}\label{bg}
 \frac{V_T(x,\ell)}{V_T(x,s)}\ge c_1(\ell/s)^4,\qquad
                         0<\ell\le s\le b.
\end{equation}
Fix $0<\eta<c_1\beta^4/4$ and let $\eps_0$ and $\vartheta$ be the
constants in Lemma~\ref{selection}. Take
$L=\max\{1,\beta/\vartheta\}$ and $b=L/\sqrt Q$.
If $M_0\ge\max\{16L^2,2C_1^2L^4/9\}$, then $b\le d/4$ and
\eqref{smallric} gives, on $B_T(x,b)$,
\[
 b^2|\Ric|(\cdot,T)\le C_1L^2\sqrt{\frac{R_0}{Q}}
 \le C_1L^2\sqrt{\frac{2}{M_0}}\le3.
\]
Here we have used $R_0d^2\le2$. Since $B_T(x,b)\subset B_T(p,r)$,
by \eqref{energy} and Lemma~\ref{selection} we can choose
$\vartheta b\le s\le b$ such that \eqref{normenergy} holds at time
$T$. On the other hand, by the choice of $L$, we have
$\ell=\beta/\sqrt Q\le\vartheta b\le s$. Combining \eqref{qm}
with \eqref{bg}, we obtain
\[
 \eta\ge\frac{s^4}{V_T(x,s)}\int_{B_T(x,s)}|\Rm|^2\dm_T
 \ge\frac{s^4 Q^2}{4}\frac{V_T(x,\ell)}{V_T(x,s)}
 \ge\frac{c_1\beta^4}{4},
\]
which is a contradiction. Hence $M_0\le C$, and consequently
$|\Rm|(\cdot,T)\le Cr^{-2}$ on $B_T(p,r/2)$. Finally, let $\gamma=\min\{1/4,C^{-1/2}\}$. For any
$y\in B_T(p,r/4)$, we have $B_T(y,\gamma r)\subset B_T(p,r/2)$
and $|\Rm|(\cdot,T)\le(\gamma r)^{-2}$ on this ball. Applying
Theorem~\ref{backthm} with center $y$ and radius $\gamma r$, we
obtain the second assertion with $c=\delta\gamma^2$ and curvature
bound $2\gamma^{-2}r^{-2}$. This completes the proof of
Theorem~\ref{energythm}.
\end{proof}

\appendix
\section{Perelman's entropy on complete manifolds}\label{app}

For the monotonicity of Perelman's $\FF$-functional and the pointed
Nash entropy on closed manifolds, see Perelman \cite{Per} and
Bamler \cite{BamH}, respectively. Hein and Naber \cite{HN}
established logarithmic Sobolev inequalities for the conjugate
heat kernel measures and obtained an $\eps$-regularity theorem
in terms of the pointed entropy. On complete manifolds with
scalar curvature bounded from below, Huang and Peng \cite[Propositions 3.2 and 3.4]{HP}
proved a differential inequality for Perelman's $\FF$-functional and
an identity for the entropy of a solution of the conjugate heat
equation with final value $\varphi^2$, where $\varphi\in C^\infty_0(M)$
and $\int_M\varphi^2\dm_T=1$.

In this appendix, under the assumptions of Theorem~\ref{distthm},
we prove the monotonicity formula for the $\FF$-functional when
the final value is an arbitrary probability measure. We then
apply this formula to the pointed Nash entropy.

Let $\nu$ be a probability measure on $(M,g(T))$, $0<T\le1$, and
let
\[
 G(y,\tau)=\int_M H(x,T;y,T-\tau)\dd\nu(x),\qquad 0<\tau\le T .
\]
By Tonelli's theorem and $P_{T-\tau,T}1=1$, we have
$\int_M G\dm_{T-\tau}=1$. We claim that $G$ is a smooth positive solution of the conjugate
heat equation. In fact, for each $x\in M$ and $0<\tau\le T$, the
integral of $H(x,T;\cdot,T-\tau)$ over $M$ with respect to
$d\mu_{T-\tau}$ is one. Applying the local $L^1$ estimate for
the conjugate heat equation and then the interior derivative
estimates, we obtain bounds for the kernel and its derivatives on
each compact space-time cylinder in $0<\tau\le T$, independently
of $x$. Thus we may differentiate under the integral sign without
any moment assumption on $\nu$.

In the following, we write $d\mu=d\mu_{T-\tau}$
and all the norms and derivatives in space are taken with respect to
$g(T-\tau)$.

\Needspace{13\baselineskip}
\begin{proposition}\label{Fprop}
Let $f=-\ln G$. Then
\begin{equation}\label{Fsharp}
 \FF(\tau):=\int_M\big(|\nabla f|^2+R\big)G\dm\le\frac n{2\tau}.
\end{equation}
Moreover, for any $0<\tau_1<\tau_2\le T$,
\begin{equation}\label{diss}
 \FF(\tau_2)-\FF(\tau_1)
 =-2\int_{\tau_1}^{\tau_2}\!\!\int_M|\Ric+\Hess f|^2G\dm\dd\tau .
\end{equation}
If $G$ is smooth and positive up to $\tau=0$ and $\FF(0)<\infty$,
then \eqref{diss} also holds for $\tau_1=0$.
\end{proposition}

\begin{proof}
Denote $S=\Ric+\Hess f$ and
\[
 W=(2\Delta f-|\nabla f|^2+R)G=(2\tr S-R-|\nabla f|^2)G .
\]
By Perelman's formula \cite[Proposition 9.1]{Per}, we have
\begin{equation}\label{pointF}
 (\partial_\tau-\Delta+R)W=-2|S|^2G.
\end{equation}
Indeed, in our notation, the expression in \cite[Proposition 9.1]{Per}
is
$\tau W+(f-\frac n2\ln(4\pi\tau)-n)G$ and
$(\partial_\tau-\Delta+R)(fG)=(|\nabla f|^2+R)G$.

Let $\chi=\chi_A(\cdot,T-\tau)$ be as in Lemma~\ref{cutoff}
and $E=(\partial_\tau+\Delta)\chi$. By \eqref{cut},
$|E|\le CA^{-2}\sqrt\chi$. Set
\[
 I=\int_M\chi|\nabla f|^2G\dm,\quad
 I_1=\int_M\sqrt\chi\,|\nabla f|^2G\dm,\quad
 J=\int_M\chi W\dm,\quad
 D=\int_M\chi|S|^2G\dm.
\]
Since $\nabla G=-G\nabla f$, integrating by parts gives
\[
 \begin{split}
 I_1&=\int_M\sqrt\chi\,(\tr S-R)G\dm+
                 \int_M\ip{\nabla\sqrt\chi}{\nabla f}G\dm\\
    &\le\sqrt{nD}+R_0+CA^{-1}\sqrt{I_1}.
 \end{split}
\]
Hence $I\le I_1\le C(1+\sqrt D)$. Multiplying both sides of
\eqref{pointF} by $\chi$ and integrating over $M$, we obtain
\begin{equation}\label{Fcut}
 J'+2D=\int_M EW\dm,\qquad
 \left|\int_M EW\dm\right|
 \le\frac C{A^2}\big(\sqrt D+1+I_1\big)
 \le\frac C{A^2}(1+\sqrt D).
\end{equation}
Here we have used $W=(2\tr S-R-|\nabla f|^2)G$.
On the other hand, denoting $B=\int_M\ip{\nabla\chi}{\nabla f}G\dm$,
we have $|B|\le CA^{-1}\sqrt I$ and
\begin{equation}\label{twoJ}
 J=\int_M\chi\tr S\,G\dm-B
     =I+\int_M\chi RG\dm-2B\ge\tfrac12 I-C.
\end{equation}

Fix $\sigma>0$. For $\tau>\sigma$, let $w=\tau-\sigma$ and
$Z=\int_M\chi|wS-g/2|^2G\dm$. Combining \eqref{Fcut} and
\eqref{twoJ}, we obtain
\begin{equation}\label{squareF}
 (w^2J)'+2Z=\frac n2\int_M\chi G\dm-2wB+w^2\int_M EW\dm .
\end{equation}
By the triangle inequality, $w\sqrt D\le\sqrt Z+\sqrt n/2$.
Since $0\le w\le1$, we have $wD^{1/4}\le(w\sqrt D)^{1/2}$.
Using $I\le C(1+\sqrt D)$ and Young's inequality, we get
\[
 2w|B|+w^2\left|\int_M EW\dm\right|
 \le \frac{Cw}{A}(1+D^{1/4})+\frac{Cw^2}{A^2}(1+\sqrt D)
 \le Z+\frac CA .
\]
Substituting this estimate into \eqref{squareF} and integrating
from $\sigma$ to $\tau$, we get
\[
 (\tau-\sigma)^2J(\tau)+\int_\sigma^\tau Z(\xi)\dd\xi
 \le\left(\frac n2+\frac CA\right)(\tau-\sigma).
\]
By \eqref{twoJ}, $I(\tau)$ is uniformly bounded in $A$. Applying
Fatou's lemma, we get $\int_M|\nabla f|^2G\dm<\infty$. Since $|B|\le CA^{-1}\sqrt I$, letting $A\to\infty$ in
\eqref{twoJ} and applying the dominated convergence theorem, we
obtain $J(\tau)\to\FF(\tau)$. Letting $A\to\infty$ and then $\sigma\to0$ in the
above inequality, we obtain \eqref{Fsharp}.

Finally, by \eqref{Fcut}, $J'+D\le C/A^2$. Integrating from $\tau_1$
to $\tau_2$ and using the finiteness of the integrals at the two
endpoints, we see that $\int_{\tau_1}^{\tau_2}D\dd\tau$ is uniformly
bounded in $A$. By Fatou's lemma, $|S|^2G$ is integrable on this
time interval. Also, by \eqref{Fcut} and the Cauchy--Schwarz inequality,
\[
 \int_{\tau_1}^{\tau_2}\left|\int_M EW\dm\right|\dd\tau\le C/A^2,
\]
where $C$ may depend on the endpoint integrals. Integrating the identity in \eqref{Fcut} from $\tau_1$ to $\tau_2$
and then letting $A\to\infty$, we obtain \eqref{diss}.
The same argument applies to $\tau_1=0$ under the additional
assumptions in the proposition.
\end{proof}

\Needspace{14\baselineskip}
\begin{corollary}\label{Nprop}
For $G_x(y,\tau)=H(x,T;y,T-\tau)$, let
\[
 \NN_{x,T}(\tau)=-\int_M G_x\ln G_x\dm-\frac n2\ln(4\pi\tau)-\frac n2.
\]
Then $\NN_{x,T}(\tau)$ is nonincreasing in $\tau$ and
\begin{align}
 |\NN_{x,T}(\tau)-\NN_{z,T}(\tau)|&
       \le\sqrt{\frac n{2\tau}+R_0}\,d_T(x,z),\label{slope}\\
 \left|\NN_{x,T}(\tau)-\ln\frac{V_T(x,\sqrt\tau)}{\tau^{n/2}}\right|
       &\le C.\label{NV}
\end{align}
\end{corollary}

\begin{proof}
By \eqref{gaussian} and \eqref{change}, we have
\[
 \left|\ln\big(G_x(y,\tau)V_T(x,\sqrt\tau)\big)\right|
 \le C\left(1+\frac{d_{T-\tau}^2(x,y)}{\tau}\right).
\]
Integrating with respect to $G_xd\mu$ and applying \eqref{expmom},
we obtain \eqref{NV}. In particular, $\int_M G_x|\ln G_x|\dm$ is
bounded on compact subintervals of $(0,T]$ for each fixed $x$.
A direct computation gives
\[
 (\partial_\tau-\Delta+R)(-G_x\ln G_x)
     =\big(|\nabla\ln G_x|^2+R\big)G_x.
\]
Multiplying both sides by the cut-off function in the proof of
Proposition~\ref{Fprop} and integrating, we get an error term bounded
in absolute value by $CA^{-2}\int_M G_x|\ln G_x|\dm$. By \eqref{Fsharp}, the integral of $(|\nabla\ln G_x|^2+|R|)G_x$
over $M$ is bounded above by $n/(2\tau)+2R_0$. Integrating first
between two positive times and then letting $A\to\infty$, we may
therefore apply the dominated convergence theorem. Since $\FF$
is continuous for $\tau>0$ by \eqref{diss}, differentiating the
resulting identity gives
\[
 \frac{d}{d\tau}\NN_{x,T}(\tau)=\FF(\tau)-\frac n{2\tau}\le0 .
\]

To prove \eqref{slope}, let $s=T-\tau$. Since $\int_M G_x\dm_s=1$,
we have
\[
 \nabla_x\NN_{x,T}(\tau)
       =-\int_M\nabla_x G_x\ln G_x\dm_s
       =-\left.\nabla_z P_{s,T}(\ln G_x)(z)\right|_{z=x}.
\]
Notice that in the last expression we keep $\ln G_x$ fixed when
taking the gradient.
Differentiation under the integral sign is justified by
\eqref{loggrad}, the above bound of $|\ln G_x|$ and
\eqref{expmom}, which give uniformly vanishing tails for $x$ in
compact sets. In fact, for $z$ in a fixed compact neighborhood
of $x$, the factor $|\ln G_x(y,\tau)|$ is bounded by
$C_{x,\tau}(1+d_s(z,y)^2)$ after enlarging the constant.
The same bound holds for $|\ln G_z(y,\tau)|$ there, since the
volumes in \eqref{NV} are locally bounded away from zero and infinity.
Thus, by \eqref{expmom}, the integrals over $M\setminus B_s(x,A)$
tend to zero uniformly in $z$ as $A\to\infty$.
We now apply \eqref{forwardgrad} to the product of $\ln G_x$
and a smooth cut-off function which is equal to one on $B_s(x,A)$,
vanishes outside $B_s(x,2A)$ and has gradient bounded by $C/A$. The extra term is bounded by
$CA^{-1}P_{s,T}|\ln G_x|(x)$.
Letting $A\to\infty$ and applying \eqref{Fsharp}, we obtain
\[
 |\nabla_x\NN_{x,T}(\tau)|\le
 P_{s,T}|\nabla_s\ln G_x|(x)
 \le\left(\int_M|\nabla_s\ln G_x|^2G_x\dm_s\right)^{1/2}
 \le\sqrt{\frac n{2\tau}+R_0}.
\]
Integrating the above inequality along a minimal geodesic joining
$x$ and $z$ with respect to $g(T)$, we obtain \eqref{slope}. This
completes the proof.
\end{proof}

\Needspace{11\baselineskip}
\textbf{Acknowledgements} The authors gratefully acknowledge the guidance and support of their advisor, Professor Meng Zhu. This work was supported by the National Key Research and Development Program of China [grant numbers 2022YFA1005502, 2024YFA1013203]; the National Natural Science Foundation of China [grant numbers 12225105, 12601097]; the Natural Science Foundation of Shanghai [grant number 25ZR1401110]; the Science and Technology Commission of Shanghai Municipality [grant number 22DZ2229014]; the China Postdoctoral Science Foundation [grant numbers 2025M773091, T2026T190818]; and the Yancheng Fundamental Research Program [grant number YCBK2026125].

\Needspace{13\baselineskip}

\end{document}